\documentclass[11pt,a4paper]{article}
\usepackage[T1]{fontenc}
\usepackage{lmodern,amsmath,amssymb,amsthm,mathtools,microtype}
\usepackage[left=26mm,right=26mm,top=24mm,bottom=25mm]{geometry}
\usepackage{enumitem}
\setlist[enumerate]{topsep=4pt,itemsep=3pt,leftmargin=2em}
\usepackage{tikz}
\usetikzlibrary{decorations.pathreplacing}
\usetikzlibrary{arrows.meta,positioning,calc}
\usepackage[font=small,labelfont=bf,margin=6pt]{caption}
\usepackage{placeins}
\usepackage[hidelinks]{hyperref}
\hypersetup{pdftitle={Graham's rearrangement conjecture in finite groups},
 pdfsubject={Graham's rearrangement problem in finite groups},bookmarksnumbered=true}
\definecolor{inkA}{HTML}{21597B}
\definecolor{inkB}{HTML}{984C1E}
\definecolor{inkN}{HTML}{38444C}
\definecolor{inkG}{HTML}{376952}
\tikzset{
 gv/.style={circle,inner sep=0pt,minimum size=3.2pt,draw=inkN,fill=white,line width=.75pt},
 basearr/.style={-{Stealth[length=1.85mm,width=1.25mm]},line width=.85pt,line cap=round},
 edgeA/.style={basearr,draw=inkA},edgeB/.style={basearr,draw=inkB},
 edgeG/.style={basearr,draw=inkG},edgeN/.style={basearr,draw=inkN},
 edgeD/.style={basearr,draw=inkN,densely dotted},
 axisg/.style={-{Stealth[length=1.4mm]},draw=inkN!50,line width=.4pt},
 el/.style={font=\small,inner sep=2pt},figtext/.style={font=\small},
 cosetbox/.style={draw=inkG!65,fill=inkG!4,rounded corners=4pt,line width=.6pt},
 rangeN/.style={draw=inkN!75,line width=.5pt},rangeB/.style={draw=inkB,line width=.65pt}
}
\newtheorem{theorem}{Theorem}[section]
\newtheorem{proposition}[theorem]{Proposition}
\newtheorem{lemma}[theorem]{Lemma}
\newtheorem{claim}[theorem]{Claim}
\newtheorem{problem}[theorem]{Problem}
\newtheorem{conjecture}[theorem]{Conjecture}
\newtheorem{corollary}[theorem]{Corollary}
\newcommand{\Cay}{\operatorname{Cay}}
\allowdisplaybreaks
\begin{document}
\title{Graham's rearrangement conjecture in finite groups}

\author{
    Peiru Kuang\thanks{Email: peiru\_k@sjtu.edu.cn}
    \quad
    Yan Wang\thanks{Corresponding author. Email: yan.w@sjtu.edu.cn}
    \\[5pt]
    School of Mathematical Sciences\\
    Shanghai Jiao Tong University\\
    Shanghai 200240, China
}

\date{}
\maketitle
\smallskip
\begin{abstract}
Let $G$ be a finite group with identity $1$. An ordering $s_1,\ldots,s_n$ of a subset $S\subseteq G\setminus\{1\}$ is called valid if the partial products $s_1,s_1s_2,\ldots,s_1s_2\cdots s_n$ are pairwise distinct. In 1971, Graham conjectured that every subset of the nonzero elements of a cyclic group of prime order admits a valid ordering. The work of Pham and Sauermann, together with earlier results, settled this conjecture for all sufficiently large primes. Recently, Kuang and Wang proved that every sufficiently large set of nonzero elements of a finite abelian group admits a valid ordering.

In this paper, we prove that there is an absolute constant $n_0$ such that every set of at least $n_0$ nonidentity elements of a finite group admits a valid ordering. We build on the methods of Kuang and Wang by extending their criterion based on additive dimension to abelian quotients. A key new ingredient of our proof is the use of return probabilities of random walks to relate the existence of long rainbow paths to the growth of balls in Cayley digraphs.
\end{abstract}

\section{Introduction}
Let $G$ be a finite group with identity $1$, and let $S\subseteq G\setminus\{1\}$ have size $n$. An ordering $s_1,\ldots,s_n$ of $S$ is \emph{valid} if its nonempty partial products $s_1,s_1s_2,\ldots,s_1s_2\cdots s_n$ are pairwise distinct. We call $S$ \emph{rearrangeable} if it admits a valid ordering. In 1971, Graham~\cite{Graham} raised the following conjecture, which was later reiterated by Erd\H{o}s and Graham~\cite{ErdosGraham}.

\begin{conjecture}[Graham]\label{conj:graham}
If $p$ is prime, then every $S\subseteq\mathbb Z_p\setminus\{0\}$ is rearrangeable.
\end{conjecture}

The study of sequences with distinct partial products dates back to the work of Gordon~\cite{Gordon}, who considered orderings of the elements of finite groups in connection with the construction of complete Latin squares. Graham's conjecture also has close connections to additive combinatorics, combinatorial designs and juggling~\cite{BucicEtAl,BuhlerEtAlJuggling,ChungGrahamJuggling,GrahamJuggling}.


Much of the earlier work towards Graham's conjecture concerned the two extreme regimes where $|S|$ is either very small or very large. Costa and Pellegrini~\cite{CostaPellegrini} established the conjecture for $|S|\le12$ using the Combinatorial Nullstellensatz. The conjecture was established for $|S|\le \log p/\log\log p$ by Kravitz~\cite{Kravitz}, using rectification. Bedert and Kravitz~\cite{BedertKravitz} subsequently extended this range to $|S|\le \exp(c(\log p)^{1/4})$ for every fixed $c>0$ and sufficiently large $p$. Costa and Della Fiore~\cite{CostaDellaFioreBounds} further improved the exponent $1/4$ to $1/3$: every subset $S\subseteq\mathbb Z_k\setminus\{0\}$ with $|S|\le\exp(c(\log p)^{1/3})$ is rearrangeable for some absolute constant $c>0$, where $p$ is the least prime divisor of $k$. At the other extreme, M\"uyesser and Pokrovskiy~\cite{MuyesserPokrovskiy} proved that every subset $S\subseteq G\setminus\{1\}$ with $|S|\ge (1-o(1))|G|$ is rearrangeable in any finite group $G$. Bedert, Buci\'c, Kravitz, Montgomery and M\"uyesser~\cite{BBKMM} extended this result to $|S|\ge |G|^{1-c}$ for some absolute constant $c>0$.
Recently, Pham and Sauermann~\cite{PhamSauermann} bridged the intermediate regime by proving Graham's conjecture for $C_\alpha\le |S|\le p^{1-\alpha}$, where $\alpha\in(0,1)$ is arbitrary and $C_\alpha>0$ depends only on $\alpha$. Together with the aforementioned results, this settled Graham's conjecture for all sufficiently large primes. 

Moving beyond prime orders, Archdeacon, Dinitz, Mattern and Stinson~\cite{ArchdeaconDinitzMatternStinson} conjectured that every subset of the nonzero elements of a finite cyclic group is rearrangeable. A stronger conjecture, due to Alspach and Liversidge~\cite{AlspachLiversidge}, asserts that the same holds for every finite abelian group. Related conjectures and earlier results on distinct partial sums in cyclic and abelian groups can be found in~\cite{CostaDellaFioreOllisRovnerFrydman,CostaMoriniPasottiPellegrini}. Costa and Della Fiore~\cite{CostaDellaFioreWeak,CostaDellaFioreBounds} also studied weak sequenceability, where one seeks to avoid zero-sum intervals of bounded length.
Costa, Della Fiore, Fontana and Vena~\cite{CostaDellaFioreFontanaVena} proved that every subset of at most $20$ nonzero elements of an abelian group admits an ordering with distinct partial sums, allowing only the initial and final sums to coincide. They extended this to sets of size at most $22$ when the sum of the set is zero. Using anticoncentration estimates based on Kneser's theorem and an absorption argument, Costa, Della Fiore, Feng and Liu~\cite{CostaDellaFioreFengLiu} established the conjecture for cyclic groups whose orders have a bounded number of sufficiently large, comparable prime factors, counted with multiplicity. 
Recently, Kuang and Wang~\cite{KuangWang} established this conjecture for sufficiently large subsets of finite abelian groups.
\begin{theorem}[Kuang and Wang]\label{KW-abelian}
There exists an absolute integer $n_0$ such that the following holds. Let $G$ be a finite abelian group and let $S\subseteq G\setminus\{0\}$ have size $n\ge n_0$. Then $S$ is rearrangeable.
\end{theorem}

\subsection{Rainbow paths in Cayley digraphs}
Finding rainbow subgraphs is an important theme in extremal graph theory, with close connections to rearrangement problems in finite groups~\cite{BucicEtAl,KuangWang}. For $S\subseteq G\setminus\{1\}$, let $\Cay(G,S)$ be the \emph{Cayley digraph} with vertex set $G$ and directed edges $x\to xs$ for $x\in G$ and $s\in S$. Its \emph{canonical coloring} assigns color $s$ to each edge $x\to xs$. An edge-coloring of a digraph is \emph{proper} if the incoming edges at each vertex have distinct colors, as do the outgoing edges. This coloring is proper, and every vertex has in-degree and out-degree $|S|$. A directed path or cycle is \emph{rainbow} if its edges have distinct colors.

If a directed walk $x_0x_1\cdots x_k$ has successive edge colors $s_1,\ldots,s_k$, then $x_i=x_0s_1\cdots s_i$ for every $1\le i\le k$. It follows that $S$ is rearrangeable if and only if $\Cay(G,S)$ contains a rainbow directed path of length $|S|-1$. 
Schrijver~\cite{Schrijver} asked whether every $d$-regular graph with a proper edge-coloring using $d$ colors contains a rainbow path of length $d-1$. Buci\'c, Frederickson, M\"uyesser, Pokrovskiy and Yepremyan~\cite{BucicEtAl} proposed the following directed analogue.

\begin{problem}[Buci\'c, Frederickson, M\"uyesser, Pokrovskiy and Yepremyan]\label{prob:directed-schrijver}
Let $H$ be a digraph in which every vertex has in-degree and out-degree $d$, with a proper edge-coloring using $d$ colors. Does $H$ contain a rainbow directed path of length $d-1$?
\end{problem}

An affirmative answer to Problem~\ref{prob:directed-schrijver} would imply the rearrangement conjecture for all finite groups. Buci\'c, Frederickson, M\"uyesser, Pokrovskiy and Yepremyan~\cite{BucicEtAl} established approximate results for rainbow paths and showed that every finite subset $S$ of a finite group has an ordering in which all but $o(|S|)$ partial products are distinct. Wilson~\cite{Wilson} subsequently proved that the digraphs in Problem~\ref{prob:directed-schrijver} contain rainbow directed paths of length $d-o(d)$. In particular, every finite subset $S$ of a finite group contains a rearrangeable subset of size $|S|-o(|S|)$. Kuang and Wang gave an affirmative answer to Problem~\ref{prob:directed-schrijver} for canonically colored Cayley digraphs over finite abelian groups with sufficiently large $d$.

\subsection{Main results}
In this paper, we extend the result of Kuang and Wang~\cite{KuangWang} to sufficiently large subsets of arbitrary finite groups.

\begin{theorem}[Main result]\label{thm:main}
There exists an absolute integer $n_0$ such that the following holds. Let $G$ be a finite group and let $S\subseteq G\setminus\{1\}$ have size $n\ge n_0$. Then $S$ is rearrangeable.
\end{theorem}

Equivalently, Theorem~\ref{thm:main} gives an affirmative answer to Problem~\ref{prob:directed-schrijver} for canonically colored Cayley digraphs over arbitrary finite groups whenever $d$ is sufficiently large.

\begin{corollary}\label{cor:rainbow-path}
There exists an absolute integer $d_0$ such that, for every finite group $G$ and every $S\subseteq G\setminus\{1\}$ of size $d\ge d_0$, the digraph $\Cay(G,S)$ with its canonical coloring contains a rainbow directed path of length $d-1$.
\end{corollary}

Our proof builds on the approach of Kuang and Wang~\cite{KuangWang}. A key ingredient of their proof is a sufficient condition for rearrangeability in terms of additive dimension. Recall that a subset $D$ of an abelian group is \emph{dissociated} if its subset sums are pairwise distinct. The \emph{additive dimension} of a set $A$, denoted by $\dim_{\mathrm{diss}}(A)$, is the maximum size of a dissociated subset of $A$. Kuang and Wang proved that an $n$-element subset of the nonzero elements of a finite abelian group is rearrangeable whenever its additive dimension is at least $C(\log n)^2/\log\log n$, for some absolute constant $C>0$.

We first extend this sufficient condition to arbitrary finite groups whose images in some abelian quotient have sufficiently large additive dimension.

\begin{theorem}\label{thm:quotient-dimension}
There is an absolute constant $C>0$ such that the following holds. Let $G$ be a finite group, let $S\subseteq G\setminus\{1\}$ have size $n\ge 3$, and let $\pi:G\to A$ be a surjective homomorphism onto an abelian group $A$. If $\dim_{\mathrm{diss}}(\pi(S))\ge C(\log n)^2/\log\log n$, then $\Cay(G,S)$ contains a rainbow directed path or cycle of length $n$. Moreover, if $\sum_{s\in S}\pi(s)\ne0$, then $\Cay(G,S)$ contains a rainbow directed path of length $n$. In particular, $S$ is rearrangeable.
\end{theorem}

A difficulty in extending the methods of Kuang and Wang to general finite groups is that even when $S$ is large, its image in every abelian quotient of $G$ may be trivial. To overcome this difficulty, we study the return probabilities of random walks and the structure of small cuts in Cayley digraphs.

\subsection{How the paths are constructed}\label{subsec:outline}

\begin{figure}[tbp]
\centering
\begin{tikzpicture}[x=1cm,y=0.94cm]
\begin{scope}
  \node[gv,label=left:$1$] (s) at (0,0) {};
  \node[gv,label=above:$a$] (a) at (1.45,.72) {};
  \node[gv,label=below:$b$] (b) at (1.45,-.72) {};
  \node[gv,label=right:{$ab=ba$}] (p) at (2.95,0) {};
  \draw[edgeA] (s)--node[el,above left]{$a$}(a);
  \draw[edgeB] (a)--node[el,above right]{$b$}(p);
  \draw[edgeB] (s)--node[el,below left]{$b$}(b);
  \draw[edgeA] (b)--node[el,below right]{$a$}(p);
  \node[figtext] at (1.55,-1.55) {$C_2\times C_2$};
\end{scope}
\begin{scope}[xshift=6.7cm]
  \node[gv,label=left:$1$] (s) at (0,0) {};
  \node[gv,label=above:$a$] (a) at (1.35,.67) {};
  \node[gv,label=below:$b$] (b) at (1.35,-.67) {};
  \node[gv,label=right:{$ab$}] (p) at (3.05,.67) {};
  \node[gv,label=right:{$ba$}] (q) at (3.05,-.67) {};
  \draw[edgeA] (s)--node[el,above left]{$a$}(a);
  \draw[edgeB] (a)--node[el,above]{$b$}(p);
  \draw[edgeB] (s)--node[el,below left]{$b$}(b);
  \draw[edgeA] (b)--node[el,below]{$a$}(q);
  \node[figtext] at (1.55,-1.55) {$S_3$,\quad $a=(12),\ b=(23)$};
\end{scope}
\end{tikzpicture}
\caption{Two colors, taken in opposite orders.}
\label{fig:order}
\end{figure}
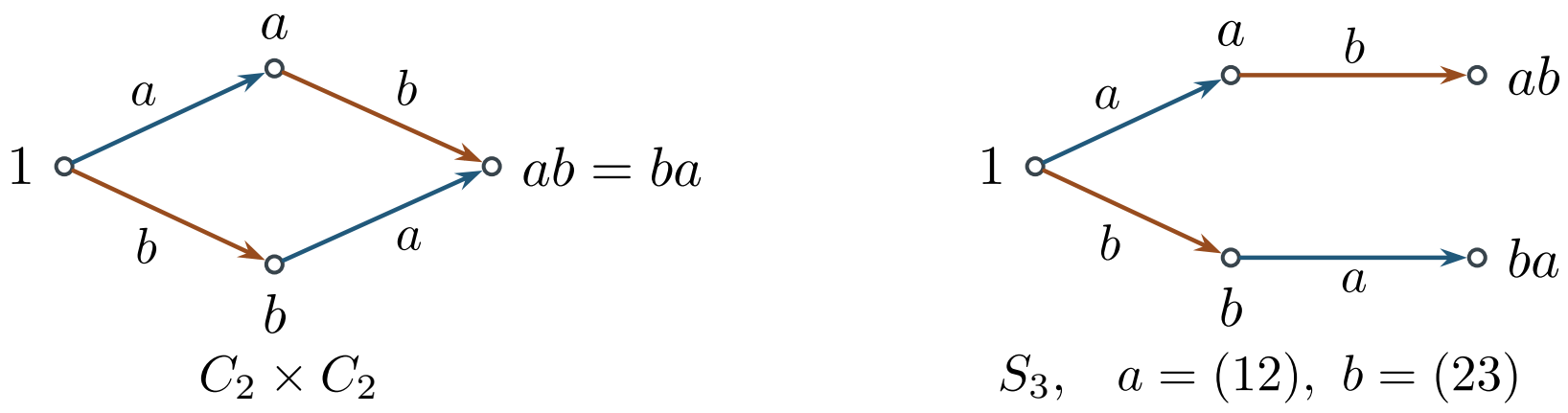

A key ingredient in the proof of Kuang and Wang \cite{KuangWang} is a large dissociated set $D$ of colors. The subset sums of $D$ are all distinct. They partition the other colors into paths and insert these paths into a random ordering of $D$~\cite[Section~4]{KuangWang}. A subwalk with coinciding initial and terminal vertices must then satisfy a subset-sum equation. In a general group the same set of colors can give different endpoints (Figure~\ref{fig:order}).

Proposition~\ref{prop:quotient-dissociation} gives a setting in which this argument still works. Suppose that a homomorphism $\phi$ to an abelian group takes $r$ colors to distinct dissociated elements. We insert paths using colors from $S\setminus D$ into a random ordering of $D$ in the original Cayley digraph. If a subwalk has the same initial and terminal vertex, then the images of its colors under $\phi$ sum to zero. Since $\phi(D)$ is dissociated, fixing the colors from $S\setminus D$ uniquely determines the subset of $D$ appearing in such a subwalk, if it exists. To deal with short subwalks meeting the ends of an inserted path, we extend the estimate of Kuang and Wang~\cite[Lemma~3.4]{KuangWang} by considering the cosets of $\ker\phi$. This allows us to construct a rainbow directed path or cycle using all $n$ colors whenever $r\ge C(\log n)^2/\log\log n$.

For general color sets, we consider a random walk associated with the Cayley digraph. If its return probability is small, we use it to control intersections between rainbow paths and obtain a rainbow directed path of length $n-1$ (Proposition~\ref{prop:lazy}). Otherwise, we find a large subset $S_0\subseteq S$ whose Cayley digraph has slow volume growth. This allows us to apply a structural theorem of Tessera and Tointon~\cite[Corollary~2.6]{TT} and study short walks via isometries of a Euclidean space of dimension at most two (Proposition~\ref{prop:model}).

Lemma~\ref{lem:planar} gives two possibilities. In the first case, almost all colors belong to a subgroup of $G$ of relatively small order. We then adapt the expansion and absorption arguments of Kuang and Wang~\cite[Section~8]{KuangWang} to construct rainbow paths in its left cosets. In the second case, we partition almost all colors into rainbow paths of length at most six, each corresponding to a translation in the geometric model. By arranging these paths according to the directions and lengths of their translation vectors, we control their intersections and construct a long rainbow path in $\Cay(G,S)$.

To control intersections between rainbow paths, we use a counting argument similar to that of Buci\'c, Frederickson, M\"uyesser, Pokrovskiy and Yepremyan~\cite[Section~7]{BucicEtAl}. For any two vertex sets $P,Q\subseteq G$, we have $\sum_{g\in G}|P\cap gQ|=|P||Q|$, since each pair $(p,q)\in P\times Q$ determines a unique element $g=pq^{-1}$. In our setting, we also need to control the intersections when the possible translates are restricted to a given set. Let $Y$ be a random element of $T\subseteq G$ such that $\Pr(Y=g)\le\lambda$ for every $g\in G$. Then, for any $x,z\in G$,
\begin{equation}\label{eq:translate-count}
\Pr(xYz\in P)\le\lambda|P\cap xTz|,
\end{equation}
since each $p\in P\cap xTz$ determines a unique value of $Y$. In Section~\ref{sec:ordering}, we use the geometric model to bound the number of vertices of the previously constructed path lying in $xTz$. The proof of Theorem~\ref{thm:main} is given in Section~\ref{sec:main-proof}.

\paragraph{Organization of the paper.}
Section~\ref{sec:prelim} introduces our notation and some basic lemmas. In Section~\ref{sec:abelian-quotient}, we prove Theorem~\ref{thm:quotient-dimension} on dissociated sets in abelian quotients. Section~\ref{sec:placement} develops a method for controlling local intersections in random orderings, which we use in Section~\ref{sec:return} to construct a valid ordering when the return probability is small. When the return probability is large, Section~\ref{sec:local-model} gives a model for short walks by Euclidean isometries in dimension at most two. Section~\ref{sec:planar} uses this model to reduce the proof to two cases. In Section~\ref{sec:ordering}, we join short rainbow paths whose model isometries are translations. In Section~\ref{sec:dense-subgroup}, we treat the case in which almost all colors lie in a subgroup of small order by constructing rainbow paths in its left cosets. Section~\ref{sec:main-proof} combines these results to prove Theorem~\ref{thm:main}.

\FloatBarrier

\section{Preliminaries}\label{sec:prelim}

Unless otherwise stated, abelian quotients are written additively, logarithms are natural, and asymptotic notation refers to $n=|S|\to\infty$. Subscripts indicate the parameters on which implicit constants may depend. For integers $a,b$, write $[a,b]=\{i\in\mathbb Z:a\le i\le b\}$ and $[m]=[1,m]$ for $m\ge0$. We write $X\mathbin{\dot\cup}Y$ and $X\triangle Y$ for disjoint union and symmetric difference, respectively. For integers $0\le j\le a$, let $(a)_j=a(a-1)\cdots(a-j+1)$, with $(a)_0=1$.

\subsection{Groups and Cayley digraphs}
For $X,Y\subseteq G$ and $x,y\in G$, write $XY=\{uv:u\in X,v\in Y\}$, $X^{-1}=\{u^{-1}:u\in X\}$ and $xXy=\{xuy:u\in X\}$. For $k\ge1$, let $X^k=\{x_1\cdots x_k:x_1,\ldots,x_k\in X\}$, with $X^0=\{1\}$. Write $\langle X\rangle$ for the subgroup generated by $X$ and $[G,G]$ for the commutator subgroup of $G$.

We allow loops of color $1$ in $\Cay(G,S)$ when $1\in S$. If $1\in X=X^{-1}$, then $X^k$ is the ball of radius $k$ about $1$ in $\Cay(\langle X\rangle,X)$. For a directed walk $P$, write $V(P)$, $c(P)$ and $|P|$ for its vertex set, color set and length, respectively. A walk is \emph{closed} if its endpoints coincide, and \emph{rainbow} if its edge colors are distinct. For a walk $P=(v_0,\ldots,v_\ell)$ and $x\in G$, write $xP=(xv_0,\ldots,xv_\ell)$ for its left translate.

\subsection{Orderings and walks}
A \emph{word} is an ordered tuple $w=(s_1,\ldots,s_r)$ of group elements. Write $|w|=r$, $\sigma(w)=s_1\cdots s_r$ and $W(w)$ for the directed walk from $1$ with successive colors $s_1,\ldots,s_r$ (cf.~\cite[Section~2.1]{KuangWang}). The empty word has product $1$, and $uv$ denotes the \emph{concatenation} of words $u$ and $v$. For $1\le i\le j\le r$, the tuple $(s_i,\ldots,s_j)$ is an \emph{interval} of $w$, \emph{proper} if $(i,j)\ne(1,r)$. A \emph{prefix} starts at the first term, and a \emph{suffix} ends at the last term. Empty prefixes and suffixes are allowed. A \emph{block} is a nonempty word of distinct nonidentity elements. Walk positions are counted with multiplicity, with all but the first called \emph{noninitial}.

For a block $w=(s_1,\ldots,s_r)$, its walk $W(w)$ has vertices $p_0=1$ and $p_i=s_1\cdots s_i$ for $i\in[r]$. Note that $p_i=p_j$ if and only if $s_{i+1}\cdots s_j=1$ for $0\le i<j\le r$. We call $w$ a \emph{path ordering} if $W(w)$ is a path, or equivalently if no nonempty interval has product $1$. The ordering is valid if and only if $s_i\cdots s_j\ne1$ for all $2\le i\le j\le r$. In particular, if no nonempty proper interval has product $1$, then $W(w)$ is a rainbow path or cycle and $w$ is valid.

Deleting the first edge of the walk of a valid ordering of $S$ yields a rainbow path of length $n-1$ in $\Cay(G,S)$. Conversely, if $x_0,\ldots,x_{n-1}$ is such a path with successive colors $s_1,\ldots,s_{n-1}$ and omitted color $s$, then $s,s_1,\ldots,s_{n-1}$ is valid, since its nonempty partial products are $sx_0^{-1}x_i$ for $0\le i<n$.

\subsection{Probability measures and random walks}
For a finite set $U$ and $0\le j\le |U|$, a \emph{uniform ordered $j$-sample} of $U$ is a uniformly chosen ordered $j$-tuple of distinct elements of $U$. For $U\subseteq G$, let $\lambda_{j,U}$ denote the distribution of the product of such a sample. Write $U^{\times k}$ for the Cartesian product of $k$ copies of $U$.

For a function $f$ on $G$ and $P\subseteq G$, write $f(P)=\sum_{g\in P}f(g)$ and $\|f\|_p=(\sum_{g\in G}|f(g)|^p)^{1/p}$ for $1\le p<\infty$. We identify a measure $\nu$ on $G$ with the function $\nu(g)=\nu(\{g\})$. For a nonnegative measure $\nu$ and $a\ge0$, let $M_a(\nu)=\max\{\nu(P):P\subseteq G,\ |P|\le a\}$. Write $\mathbf1_P$ for the \emph{indicator} of a set or event $P$, and $\delta_x$ for the \emph{Dirac measure} at $x$.

For functions $f,h\colon G\to\mathbb C$, define their \emph{convolution} by $(f*h)(x)=\sum_{g\in G}f(g)h(g^{-1}x)$, and write $\check f(g)=f(g^{-1})$. Let $f^{*t}$ denote the \emph{$t$-fold convolution} of $f$, with $f^{*0}=\delta_1$. For a finite abelian group $H$, let $\widehat H$ be its \emph{character group}, consisting of homomorphisms from $H$ to the complex unit circle. The \emph{Fourier transform} of $f\colon H\to\mathbb C$ is $\widehat f(\chi)=\sum_{h\in H}f(h)\overline{\chi(h)}$. Parseval's identity gives $\|f\|_2^2=|H|^{-1}\sum_{\chi\in\widehat H}|\widehat f(\chi)|^2$.

Let $\ell^2(G)$ be the space of complex-valued functions on $G$ with inner product $\langle f,h\rangle=\sum_{x\in G}f(x)\overline{h(x)}$. For $g\in G$, define the \emph{left and right regular representations} by $L_gf(x)=f(g^{-1}x)$ and $R_gf(x)=f(xg)$. For an operator $T$ on $\ell^2(G)$, let $T^*$ be its adjoint, $I$ the identity operator and $\tau(T)=|G|^{-1}\operatorname{Tr}(T)$ its \emph{normalized trace}. We have $\tau(L_g)=\tau(R_g)=\mathbf1_{\{1\}}(g)$. For $1\le p<\infty$, the \emph{normalized Schatten $p$-norm} is $\|T\|_p=\tau((T^*T)^{p/2})^{1/p}$.

Let $\mu$ be the uniform probability measure on $S$, and set $\eta=(\delta_1+\mu)/2$ and $\theta=\check\eta*\eta$. The associated random walk moves from $x$ to $xa^{-1}b$, with $a,b$ chosen independently according to $\eta$ at each step. Its \emph{return probability} after $t$ steps is $p_t=\theta^{*t}(1)$. Since $\theta=(\delta_1+\mu+\check\mu+\check\mu*\mu)/4$, it is symmetric and $\theta\ge\mu/4$. For either representation $T=L,R$, the operator $\sum_g\theta(g)T_g=(\sum_g\eta(g)T_g)^*(\sum_g\eta(g)T_g)$ is positive semidefinite, and its $t$th power has normalized trace $p_t$.

\subsection{Euclidean isometries}\label{subsec:isometries}
Let $O(d)=\{U\in\mathbb R^{d\times d}:U^\top U=I\}$ denote the \emph{orthogonal group}, where $I$ is the identity matrix. An \emph{isometry} of $\mathbb R^d$ is a distance-preserving map $x\mapsto v+Ux$, represented by $(v,U)$, with \emph{translation vector} $v\in\mathbb R^d$ and \emph{linear part} $U\in O(d)$. Composition is given by $(v,U)(w,V)=(v+Uw,UV)$. An isometry of the form $(v,I)$ is a \emph{translation}, nonzero if $v\ne0$. For $F\le O(d)$, write $\mathbb R^d\rtimes F$ for the group of isometries with linear parts in $F$.

A \emph{full lattice} in $\mathbb R^d$ is the subgroup generated over $\mathbb Z$ by a basis of $\mathbb R^d$. A closed subgroup $K$ of a topological group $L$ is \emph{cocompact} if $L/K$ is compact.

Given $S_0\subseteq S$, assign an isometry $z(s)$ to each $s\in S_0$. For a walk traversing edges of colors $s_1,\ldots,s_r\in S_0$, write $w=(s_1^{\varepsilon_1},\ldots,s_r^{\varepsilon_r})$, where $\varepsilon_i=1$ for a forward step and $\varepsilon_i=-1$ for a reverse step. The specified colors and directions determine the group product $\sigma(w)=s_1^{\varepsilon_1}\cdots s_r^{\varepsilon_r}$ and the \emph{model isometry} $z(w)=z(s_1)^{\varepsilon_1}\cdots z(s_r)^{\varepsilon_r}$.

\subsection{Random orderings}\label{subsec:random-orderings}
To construct rainbow paths via random orderings, we need bounds on conditional probabilities and on the probability that two ordered samples have equal products. Part (ii) below extends the conditioning estimate of Kuang and Wang~\cite[Lemma~3.3(i),(ii)]{KuangWang}.

\begin{lemma}\label{lem:ordered-color-exposure}
Let $D\subseteq G$ have size $N$ and let $(C_1,\ldots,C_N)$ be a uniformly random ordering of $D$. For $I\subseteq[N]$, write $C_I=(C_i)_{i\in I}$, with the indices taken in increasing order.
\begin{enumerate}
\item[(i)] Let $I,J\subseteq[N]$ be disjoint with $|I|=k$ and $|J|=d$, and let $Z$ be a tuple of $k$ independent uniform elements of $D$. For every $\mathcal A\subseteq D^{\times k}$ and every possible value $\mathbf c$ of $C_J$,
\[
\Pr(C_I\in\mathcal A\mid C_J=\mathbf c)
\le\frac{(N)_k}{(N-d)_k}\Pr(C_I\in\mathcal A)
\le\frac{N^k}{(N-d)_k}\Pr(Z\in\mathcal A).
\]
The same bounds hold for events involving an additional independent random variable.

\item[(ii)] Let $\mathcal U$ be a family of pairwise disjoint subsets of $[N]$ and, for each $U\in\mathcal U$, let $H_U$ be an event determined by $C_U$. Write $J_U=\bigcup_{V\in\mathcal U\setminus\{U\}}V$. Suppose that, for some $\rho\in[0,1)$, we have $\Pr(H_U\mid C_{J_U}=\mathbf c)\ge1-\rho$ for every $U\in\mathcal U$ and every possible value $\mathbf c$ of $C_{J_U}$. Let $H=\bigcap_{U\in\mathcal U}H_U$. Then $\Pr(H)\ge(1-\rho)^{|\mathcal U|}$.

Let $E$ be an event determined by $C_I$, where $I\subseteq[N]$ and $|I|=k$. Define $\mathcal U_I=\{U\in\mathcal U:U\cap I\ne\emptyset\}$, $q=|\mathcal U_I|$ and $b=\sum_{U\in\mathcal U\setminus\mathcal U_I}|U|$. Then
\[
\Pr(E\mid H)\le\frac{(N)_k}{(N-b)_k(1-\rho)^q}\Pr(E).
\]

\item[(iii)] Let $1\le j<u\le N$ and let $U$ be a uniformly random $u$-subset of $D$. Then
\[
\mathbb E\|\lambda_{j,U}\|_2^2
\le \binom{u}{j}^{-1}+\frac{1}{N-\min\{u,2j\}+1}.
\]
\end{enumerate}
\end{lemma}

\begin{proof}
(i) Conditional on $C_J=\mathbf c$, the tuple $C_I$ is uniform over the $(N-d)_k$ ordered $k$-tuples avoiding the entries of $\mathbf c$ and having distinct entries. For each tuple $\mathbf x$ of distinct elements of $D$, we have $\Pr(C_I=\mathbf x)=(N)_k^{-1}$ and $\Pr(Z=\mathbf x)=N^{-k}$. Both bounds follow by summing over such tuples in $\mathcal A$. Conditioning on the additional random variable proves the last assertion.

(ii) Write $\mathcal U=\{U_1,\ldots,U_m\}$. Since each $\bigcap_{j<i}H_{U_j}$ is determined by $C_{J_{U_i}}$, the assumption implies
\[
\Pr(H)=\prod_{i=1}^m\Pr\left(H_{U_i}\mid\bigcap_{j<i}H_{U_j}\right)\ge(1-\rho)^m.
\]
Let $H_0=\bigcap_{U\in\mathcal U\setminus\mathcal U_I}H_U$ and $J=\bigcup_{U\in\mathcal U\setminus\mathcal U_I}U$. Since $I\cap J=\emptyset$, $|J|=b$ and $H_0$ is determined by $C_J$, part (i) gives $\Pr(E\mid H_0)\le (N)_k\Pr(E)/(N-b)_k$. The same successive conditioning argument gives $\Pr(H\mid H_0)\ge(1-\rho)^q$. Therefore,
\[
\Pr(E\mid H)\le\frac{\Pr(E\mid H_0)}{\Pr(H\mid H_0)}
\le\frac{(N)_k}{(N-b)_k(1-\rho)^q}\Pr(E).
\]

(iii) Let $U=\{C_1,\ldots,C_u\}$. Independently of the ordering of $D$, choose two independent uniform ordered $j$-samples $\mathbf a=(a_1,\ldots,a_j)$ and $\mathbf b=(b_1,\ldots,b_j)$ of $[u]$. Let $X=C_{a_1}\cdots C_{a_j}$ and $Y=C_{b_1}\cdots C_{b_j}$. Conditional on $U$, the elements $X,Y$ are independent with distribution $\lambda_{j,U}$, so $\Pr(X=Y)=\mathbb E\|\lambda_{j,U}\|_2^2$.

Write $I=\{a_1,\ldots,a_j\}$ and $J=\{b_1,\ldots,b_j\}$. We have $\Pr(I=J)=\binom{u}{j}^{-1}$. Fix $\mathbf a,\mathbf b$ with $I\ne J$, choose $h\in I\setminus J$ and expose $C_i$ for $i\in(I\cup J)\setminus\{h\}$. Now $Y$ is fixed and $X=xC_hy$ for fixed $x,y\in G$. Thus equality requires $C_h=x^{-1}Yy^{-1}$. As $|I\cup J|\le\min\{u,2j\}$, the conditional probability of equality is at most $(N-\min\{u,2j\}+1)^{-1}$. The result follows by considering $I=J$ and $I\ne J$ separately.
\end{proof}

\FloatBarrier

\section{A dissociated set in an abelian quotient}\label{sec:abelian-quotient}

We prove an extension of the additive-dimension criterion of Kuang and Wang~\cite[Theorem~1.8]{KuangWang} to abelian quotients. 

\begin{proposition}\label{prop:quotient-dissociation}
There is an absolute constant $A>0$ such that the following holds. Let $S\subseteq G\setminus\{1\}$ have size $n\ge3$, and let $\phi\colon\langle S\rangle\to H$ be a homomorphism to an abelian group. If $\dim_{\mathrm{diss}}(\phi(S))\ge A(\log n)^2/\log\log n$, then $\Cay(G,S)$ contains a rainbow directed path or cycle of length $n$.
\end{proposition}

\begin{proof}
We may assume that $G=\langle S\rangle$ and $H=\phi(G)$. It suffices to prove the assertion for sufficiently large $n$ with one fixed constant $A$. Let $D\subseteq S$ be a set of $r=\lfloor A(\log n)^2/\log\log n\rfloor$ elements whose images are distinct and dissociated, and set $R=S\setminus D$. Let $t=\lceil B\log n/\log\log n\rceil$, where $B$ is sufficiently large and then $A$ is sufficiently large in terms of $B$, and fix $\tau=1/16000$ and $\eta=1/100$.

For $1\le j<t$, write $\nu_j=\lambda_{j,D}$, let $K=\sum_{j=1}^{t-1}e^{\tau j}\nu_j$, and define $\bar K(h)=\sum_{g\in\phi^{-1}(h)}K(g)$ for $h\in H$. For $P\subseteq G$, let $\Lambda(P)=K(P^{-1})$. Since $\phi$ is injective on $D$, the function $\bar K$ is the weighted sum of the distributions of the sums of uniform $j$-subsets of $\phi(D)$, with weights $e^{\tau j}$ for $1\le j<t$. By~\cite[Lemma~3.2]{KuangWang}, for every $g\in G$, we have $K(g)\le\bar K(\phi(g))\le2/r$.

\begin{claim}
For every $\theta>0$ and every $P\subseteq G$ with $|P|\le e^{r/100}$,
\[
\max\big\{|\{x\in G:\Lambda(xP)>\theta\}|,\ |\{y\in G:\Lambda(Py)>\theta\}|\big\}
\le10^{12}\theta^{-2}|P|.
\]
\end{claim}

Indeed, let $u(a)=|P\cap\phi^{-1}(a)|^{1/2}$ for each $a\in H$. Since $H$ is abelian, applying the triangle inequality on each fiber of $\phi$ gives $\max\{\|(K*\mathbf1_P)|_{\phi^{-1}(a)}\|_2,\|(\mathbf1_P*K)|_{\phi^{-1}(a)}\|_2\}\le\sum_{g\in G}K(g)u(a-\phi(g))=(\bar K*u)(a)$. Thus both $\|K*\mathbf1_P\|_2$ and $\|\mathbf1_P*K\|_2$ are at most $\|\bar K*u\|_2$. Since $r\ge10^{12}t$, by the Fourier estimate in the proof of \cite[Lemma~3.4]{KuangWang}, we have $|\widehat{\bar K}|\le8\cdot10^5$ for all but an $e^{-r/10}$ fraction of the characters of $H$, and $|\widehat{\bar K}|\le te^{\tau t}$ for every character of $H$. By Parseval's identity, we have $\|\bar K*u\|_2^2\le6.4\cdot10^{11}\|u\|_2^2+t^2e^{2\tau t-r/10}\|u\|_1^2\le10^{12}|P|$, where the last inequality follows from $\|u\|_2^2=|P|$, $\|u\|_1\le|P|$ and $|P|\le e^{r/100}$. The claim now follows from $\Lambda(xP)=(\mathbf1_P*K)(x^{-1})$ and $\Lambda(Py)=(K*\mathbf1_P)(y^{-1})$. \hfill $\blacksquare$

\medskip

For a directed path $B$, let $P(B)$ and $Q(B)$ be the sets of products of the nonempty prefixes and suffixes of its color sequence, respectively. We will partition $R$ into the color sets of rainbow directed paths $B_1,\ldots,B_q$ from $1$ such that $q\le C_0\log(en)$ and $\max\{\Lambda(P(B_i)),\Lambda(Q(B_i))\}\le\eta$ for every $i\in[q]$, where $C_0$ is an absolute constant.

Let $L=\lceil10^{15}\eta^{-2}\rceil$. Given a set $X$ of unused colors with $|X|\ge3L$, set $\ell=\lfloor|X|/L\rfloor$. Greedily choose a rainbow path $C$ of length $\ell-2$ from $1$ using colors in $X$, since each step excludes at most $2\ell$ colors. Write $v$ for its endpoint, and let $P=P(C)\cup\{1\}$, $Q=Q(C)\cup\{1\}$ and $X'=X\setminus c(C)$.

Choose $x\in X'$ with $1\notin xP$ and $\Lambda(xP)\le\eta/2$. Next choose $y\in X'\setminus\{x\}$ with $1\notin Qy$, $\Lambda(Qy)\le\eta/2$ and $xvy\ne1$. Indeed, $|P|,|Q|\le\ell\le e^{r/100}$, so the claim excludes at most $4\cdot10^{12}\eta^{-2}\ell$ choices at each step. The other restrictions exclude at most $\ell+2$ colors, and $|X'|\ge(L-1)\ell+2>4\cdot10^{12}\eta^{-2}\ell+\ell+2$. Adding $x$ before and $y$ after the color sequence of $C$ gives a rainbow path $B'$: its vertices are $1$, those in $xP$, and $xvy$, all distinct by the choice of $x$ and $y$. Since $P(B')=xP\cup\{xvy\}$ and $Q(B')=Qy\cup\{xvy\}$, each of their $\Lambda$-values is at most $\eta/2+2/r\le\eta$.

Remove the colors of $B'$ and repeat while $|X|\ge3L$. Each step removes $\ell\ge |X|/(2L)$ colors, so there are at most $1+2L\log n$ such steps. Treat each of the fewer than $3L$ remaining colors as a one-edge path, for which both $\Lambda$-values are at most $2/r$. We obtain the desired paths with $C_0=10L$.

Let $M=(q+1)t$. We take $A$ sufficiently large that $4M/r\le\tau$ and $r-M\ge t$. Choose a uniformly random permutation $\pi_1,\ldots,\pi_r$ of $D$ and insert the color sequence of $B_i$ immediately after $\pi_{it}$ for each $i\in[q]$ (see Figure~\ref{fig:insertion}). For $0\le i\le q$, let $U_i=\{it+1,\ldots,(i+1)t\}$. For convenience, let $B_0$ and $B_{q+1}$ be paths of length zero. Let $\mathcal G$ be the event that for every $0\le i\le q$ and $1\le j<t$, the product of the first $j$ entries indexed by $U_i$ is not the inverse of any nonempty suffix product of $B_i$, and the product of the last $j$ entries indexed by $U_i$ is not the inverse of any nonempty prefix product of $B_{i+1}$.

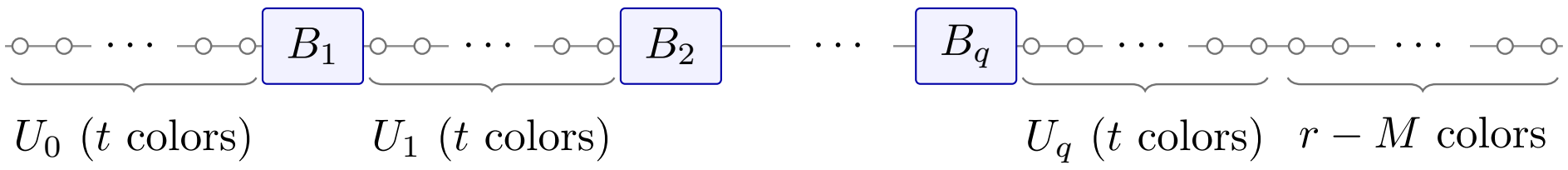
\begin{figure}[tbp]
\centering
\begin{tikzpicture}[
    x=1cm,y=1cm,font=\small,
    line/.style={draw=black!45,line width=.45pt},
    elt/.style={circle,draw=black!55,fill=white,inner sep=0pt,minimum size=3.5pt,line width=.45pt},
    pathbox/.style={draw=blue!65!black,fill=blue!5,rounded corners=1pt,minimum width=8mm,minimum height=6mm,inner sep=2pt},
    groupbrace/.style={decorate,decoration={brace,mirror,amplitude=3pt},draw=black!55,line width=.45pt}
]
\draw[line] (0,0)--(12.4,0);

\foreach \a in {0,2.85,8.05}{
    \foreach \b in {.12,.47,1.58,1.93}{
        \node[elt] at ({\a+\b},0) {};
    }
    \node[fill=white,inner xsep=3pt,inner ysep=1pt] at ({\a+1.025},0) {$\cdots$};
}

\node[pathbox] at (2.45,0) {$B_1$};
\node[pathbox] at (5.30,0) {$B_2$};
\node[fill=white,inner xsep=5pt] at (6.66,0) {$\cdots$};
\node[pathbox] at (7.65,0) {$B_q$};

\foreach \a in {10.28,10.63,11.94,12.29}{
    \node[elt] at (\a,0) {};
}
\node[fill=white,inner xsep=4pt,inner ysep=1pt] at (11.28,0) {$\cdots$};

\foreach \a/\i in {0/0,2.85/1,8.05/q}{
    \draw[groupbrace] ({\a+.05},-.25)--({\a+2},-.25)
        node[midway,below=5pt] {$U_{\i}$ ($t$ colors)};
}

\draw[groupbrace] (10.21,-.25)--(12.36,-.25)
    node[midway,below=5pt] {$r-M$ colors};
\end{tikzpicture}
\caption{Inserting the color sequences of $B_1,\ldots,B_q$ into a uniformly random ordering of $D$. Each circle represents a color of $D$, and each $U_i$ consists of $t$ consecutive positions of the ordering.}
\label{fig:insertion}
\end{figure}

For $0\le i\le q$, let $P_i$ and $Q_i$ denote the sets of nonempty prefix and suffix products of $B_i$, respectively, and let $\mathcal G_i$ be the event that both requirements on $U_i$ hold. Thus $\mathcal G=\bigcap_{i=0}^q\mathcal G_i$.
Fix $i\in[0,q]$ and $J=\bigcup_{i'\in I}U_{i'}$, where $I\subseteq[0,q]\setminus\{i\}$. For every event $E$ depending on $j<t$ prescribed positions in $U_i$ and every possible value $\mathbf c$ of $\pi_J=(\pi_j)_{j\in J}$, by Lemma~\ref{lem:ordered-color-exposure}(i),
\[
\Pr(E\mid\pi_J=\mathbf c)
\le \frac{(r)_j}{(r-|J|)_j}\Pr(E)
\le e^{4Mj/r}\Pr(E)
\le e^{\tau j}\Pr(E).
\]
Hence, by the definition of $\Lambda$,
\[
\Pr(\mathcal G_i^c\mid\pi_J=\mathbf c)
\le \sum_{j=1}^{t-1}e^{\tau j}
\bigl(\nu_j(Q_i^{-1})+\nu_j(P_{i+1}^{-1})\bigr)
=\Lambda(Q_i)+\Lambda(P_{i+1})
\le 2\eta.
\]
Let $\rho=2\eta$. By Lemma~\ref{lem:ordered-color-exposure}(ii), we have $\Pr(\mathcal G)\ge(1-\rho)^{q+1}$. Moreover, for any event $E$ depending on $s\le r/20$ prescribed positions that meet exactly $b$ of the sets $U_i$, we have
\begin{equation}\label{eq:quotient-conditional}
\Pr(E\mid\mathcal G)
\le \frac{(r)_s}{(r-M+bt)_s(1-\rho)^b}\Pr(E)
\le e^{4Ms/r}(1-\rho)^{-b}\Pr(E).
\end{equation}

Consider a nonempty proper subwalk $W$ of the resulting rainbow walk, and let $h$ be the number of its colors in $D$. If $h=0$, then $W$ lies in some $B_i$ and hence is not closed. Since the first and last colors of the resulting walk belong to $D$, we have $h<r$. Suppose that $1\le h<t$. Under $\mathcal G$, if $W$ is closed, then it must contain an entire $B_i$ with colors from $D$ on both sides, since every nonempty sequence of distinct colors from $D$ has nonzero sum in $H$ and $\mathcal G$ excludes the other cases. Thus $h\ge2$, and there are at most $q(h-1)$ possible choices for the positions of $W$. For each such choice, the images of its $D$-colors must have a prescribed sum in $H$, which occurs with probability at most $\binom rh^{-1}$ by dissociation. Since these positions meet at most two of the sets $U_i$, by \eqref{eq:quotient-conditional}, the conditional probability that there exists such a closed subwalk is at most $O\big(q\sum_{h=2}^{t-1}he^{\tau h}/\binom rh\big)=O(q/r^2)$, where the last equality follows since the ratio of consecutive summands is $O(t/r)=o(1)$.

If $t\le h\le r-t$, then for each choice of the positions of $W$, its colors in $R$ are fixed. By dissociation, the probability that $W$ is closed is at most $\binom rh^{-1}$. Since there are at most $n^2$ choices for $W$, the conditional probability that there exists such a closed subwalk is at most $n^2(1-\rho)^{-(q+1)}/\binom rt=o(1)$, where the last equality follows from $\log\binom rt\ge t\log(r/t)=(B+o(1))\log n$ and the choice $B=100(C_0+1)$.

Finally, suppose that $h=r-s$ for some $1\le s<t$. Then $W$ contains every $B_i$ and omits only $s$ colors from $D$ at the two ends of the resulting walk. There are $s+1$ choices for the omitted positions. For each such choice, if $W$ is closed, then the images of the omitted colors must sum to $\sum_{z\in S}\phi(z)$. Since $r-M\ge t$, the omitted positions meet at most one of the sets $U_i$. By dissociation and \eqref{eq:quotient-conditional}, the conditional probability that there exists such a closed subwalk is at most $O\big(\sum_{s=1}^{t-1}(s+1)e^{\tau s}/\binom rs\big)=O(1/r)$. As $q=O(\log n)$, the sum of the three conditional probabilities is $o(1)$. Hence there exists a rainbow directed walk with color set $S$ containing no nonempty proper closed subwalk. Such a walk is either a path or a cycle, and is a path whenever $\sum_{z\in S}\phi(z)\ne0$.
\end{proof}

\FloatBarrier

Theorem~\ref{thm:quotient-dimension} follows by applying Proposition~\ref{prop:quotient-dissociation} with $\phi=\pi|_{\langle S\rangle}$.

\section{Random orderings and local intersections}\label{sec:placement}

Fix an integer $m\ge2$ and a probability distribution on $[1,\lfloor m/2\rfloor]$. Given an $m$-set $U$ of blocks, choose $j$ according to this distribution and let $w$ be the concatenation of a uniform ordered $j$-sample of $U$. Let $\nu_U$ be the distribution of $\sigma(w)$. Given $\xi>0$, we call $U$ \emph{good} if $\|\nu_U\|_2^2\le200\xi$. Let $\beta(U)$ be the probability that the concatenation of a uniform ordering of $U$ is not a path ordering.

We use the Lov\'asz Local Lemma for random bijections developed by Lu and Sz\'ekely~\cite{LS} and extended to independent random bijections by Kam\v{c}ev, Sudakov and Volec~\cite{KSV}. Let $X$ and $Y$ be finite sets with partitions $X=X_1\cup\cdots\cup X_r$ and $Y=Y_1\cup\cdots\cup Y_r$ such that $|X_i|=|Y_i|$ for all $i\in[r]$. Let $\Omega$ be the space of all bijections $\pi:X\to Y$ satisfying $\pi(X_i)=Y_i$ for all $i\in[r]$, equipped with the uniform distribution. We identify a matching between $X$ and $Y$ with a bijection $f:A\to B$, where $A\subseteq X$ and $B\subseteq Y$. For each such matching satisfying $f(A\cap X_i)\subseteq Y_i$ for all $i\in[r]$, the corresponding \emph{canonical event} is $E_f=\{\pi\in\Omega:\pi(x)=f(x)\text{ for all }x\in A\}$. Two canonical events $E_f$ and $E_g$ \emph{conflict} if $f\cup g$ is not a matching.

Let $\mathcal E$ be a family of canonical events and write $E\sim E'$ if $E$ and $E'$ conflict. By Lu and Sz\'ekely~\cite[Theorem~1]{LS} and Kam\v{c}ev, Sudakov and Volec~\cite[Theorem~A.1]{KSV}, the graph on $\mathcal E$ with edges joining conflicting events is a negative dependency graph. Suppose that $\Pr(E)\le1/4$ and $\sum_{E'\sim E}\Pr(E')\le1/8$ for every $E\in\mathcal E$. Then $\prod_{E'\sim E}(1-2\Pr(E'))\ge1-2\sum_{E'\sim E}\Pr(E')\ge3/4$. Thus, applying the Lov\'asz Local Lemma~\cite[Lemma~3]{LS} with $x_E=2\Pr(E)$, we obtain
\begin{equation}\label{eq:permutation-lll}
\Pr\Bigl(\bigcap_{E\in\mathcal E}\overline E\Bigr)\ge\prod_{E\in\mathcal E}(1-2\Pr(E))\ge\exp\Bigl(-4\sum_{E\in\mathcal E}\Pr(E)\Bigr).
\end{equation}

We first bound from below the probability that every part $U$ of a random partition satisfies $\beta(U)\le\theta$.

\begin{lemma}\label{lem:block-partition}
Fix $D\ge1$ and $\theta>0$. Let $\mathcal H$ be a family of $N\ge n^{9/10}$ color-disjoint path orderings in a finite group $G$, all of the same length at most $D$. Suppose that each $g\in G$ is the product of a nonempty interval in at most $\Delta=O(\log(2n))$ blocks, and that $m\mid N$ and $m=O(n^{1/4})$. If $(U_1,\ldots,U_{N/m})$ is a uniform partition of $\mathcal H$ into $m$-sets, then, for sufficiently large $n$,
\[
\Pr\big(\beta(U_i)\le\theta\text{ for all }i\in[N/m]\big)\ge\exp(-O_{D,\theta}(m\Delta)).
\]
\end{lemma}

\begin{proof}
Choose a uniform permutation of $\mathcal H$ and divide it into consecutive $m$-sets $U_1,\ldots,U_{N/m}$. For each $i\in[N/m]$, let $w_i$ be the concatenation of the blocks in $U_i$ in their permutation order. We claim that, for every $B\in\mathcal H$,
\begin{equation}\label{eq:block-partition-expectation}
\max\big\{\mathbb E\beta(U_i),\mathbb E[\beta(U_i)\mid B\in U_i]\big\}\le\frac{D^2m^2\Delta}{N-m+1}.
\end{equation}
Indeed, condition on $B\in U_i$ and its position. Since each block is a path ordering, any nonempty interval $I$ of $w_i$ with $\sigma(I)=1$ meets at least two blocks. For each of the at most $(Dm)^2$ choices of the end positions of $I$, expose all blocks in $U_i$ except one meeting $I$ and distinct from $B$. The condition $\sigma(I)=1$ determines the product of a nonempty interval in the remaining block, so at most $\Delta$ of the $N-m+1$ available blocks satisfy this condition. Summing over all choices of $I$ gives the conditional estimate in \eqref{eq:block-partition-expectation}, which also implies the unconditional estimate.

Let $\mathcal E_i$ be the family of canonical events specifying the blocks at the $m$ positions corresponding to $U_i$ for which $\beta(U_i)>\theta$, and let $\mathcal E=\bigcup_{i\in[N/m]}\mathcal E_i$. By \eqref{eq:block-partition-expectation} and Markov's inequality, for every $i\in[N/m]$ and $B\in\mathcal H$,
\[
\max\big\{\Pr(\beta(U_i)>\theta),\Pr(\beta(U_i)>\theta\mid B\in U_i)\big\}\le p:=\frac{D^2m^2\Delta}{\theta(N-m+1)}.
\]

For each $E\in\mathcal E_i$, let $U_E$ be the set of blocks specified by $E$. If $E'\sim E$, then either $E'\in\mathcal E_i$ or $E'$ assigns some $B\in U_E$ to $U_j$ for some $j\ne i$. Hence
\[
\sum_{E'\sim E}\Pr(E')\le p+\sum_{j\ne i}\sum_{B\in U_E}\Pr(B\in U_j,\beta(U_j)>\theta)\le(m+1)p=o(1).
\]
Moreover, $\Pr(E)\le p=o(1)$ and $\sum_{E\in\mathcal E}\Pr(E)\le Np/m=O_{D,\theta}(m\Delta)$. The result follows from \eqref{eq:permutation-lll}.
\end{proof}

We next use \eqref{eq:permutation-lll} to avoid events depending on the assignments to a bounded number of consecutive parts.

\begin{lemma}\label{lem:local-assignment}
Fix positive integers $C,W$. There exist $\delta_0>0$ and a positive integer $M_0$ such that the following holds. Let $P_1,\ldots,P_u$ be a partition of a set of positions $P$, with $|P_i|\le C$ for each $i\in[u]$. Partition $P$ and a set of objects $A$ into corresponding classes of equal size at least $M_0$, and let $\pi:P\to A$ be a uniformly random bijection respecting these classes. For each $i\in[u+1]$, let $I_i=[i-W+1,i]\cap[u]$, let $V_i=\bigcup_{j\in I_i}P_j$, and let $H_i$ be an event depending only on $\pi|_{V_i}$. Suppose that $\Pr(H_i)\le\delta_0$ for every $i\in[u+1]$ and $\Pr(H_i\mid\pi(x)=a)\le\delta_0$ whenever $2\le i\le u$, $x\in V_i$ and $\Pr(\pi(x)=a)>0$. Then $\Pr(\bigcap_{i=1}^{u+1}\overline H_i)>0$.
\end{lemma}

\begin{proof}
Let $k_0=CW$. For each $i\in[u+1]$, let $\mathcal E_i$ be the family of canonical events specifying assignments on $V_i$ for which $H_i$ occurs, and let $\mathcal E=\bigcup_{i\in[u+1]}\mathcal E_i$. Note that $|V_i|\le k_0$ and $\sum_{E\in\mathcal E_i}\Pr(E)=\Pr(H_i)\le\delta_0$.

Fix $E\in\mathcal E_i$ and let $A_E$ be the set of objects specified by $E$. For each $a\in A_E$, let $Q_a$ be the corresponding class of positions and $M_a=|Q_a|\ge M_0$. If $E'\in\mathcal E_j$ conflicts with $E$, then either $I_i\cap I_j\ne\emptyset$ or $E'$ assigns some $a\in A_E$ to a position in $V_j$. Since $|\{j:I_i\cap I_j\ne\emptyset\}|\le2W$, we have
\begin{align*}
\sum_{E'\sim E}\Pr(E')&\le2W\delta_0+\sum_{a\in A_E}\sum_{j=1}^{u+1}\sum_{x\in V_j\cap Q_a}\Pr(H_j,\pi(x)=a)\\
&\le2W\delta_0+\sum_{a\in A_E}\left(\frac{\delta_0}{M_a}\sum_{j=2}^{u}|V_j\cap Q_a|+\frac{|V_1\cap Q_a|+|V_{u+1}\cap Q_a|}{M_a}\right)\\
&\le(2W+k_0W)\delta_0+\frac{2k_0^2}{M_0},
\end{align*}
where the last inequality follows from $|A_E|\le k_0$ and $\sum_{j=2}^{u}|V_j\cap Q_a|\le WM_a$. Taking $\delta_0$ sufficiently small and $M_0$ sufficiently large, we have $\Pr(E)\le\delta_0\le1/4$ and $\sum_{E'\sim E}\Pr(E')\le1/8$. The result follows from \eqref{eq:permutation-lll}.
\end{proof}

We next apply Lemmas~\ref{lem:block-partition} and~\ref{lem:local-assignment} to random orderings of colors and short rainbow paths. Let $A_1,\ldots,A_u$ be an ordered list of parts, each containing at most $C$ positions for $m$-sets, with a prescribed family for each position. In each part, specify two positions, which we call \emph{distinguished} positions. Assign disjoint $m$-sets to these positions and let $U_{i,1}$ and $U_{i,2}$ be the sets assigned to the distinguished positions of $A_i$. Independently sample words $w_{i,1}$ and $w_{i,2}$ from $U_{i,1}$ and $U_{i,2}$, respectively, and let $B_i=w_{i,1}w_{i,2}$. Let $X_i$ be the concatenation of a uniform ordering of the remaining blocks in $A_i$. Given an independent random word $B$ in distinct colors outside the families, let $B_{u+1}=B$, $X_0=\emptyset$ and $C_i=B_iX_{i-1}$ for $i\in[u+1]$. Conditional on the assigned sets, the choices for different parts and for $B$ are independent.

Fix an integer $\ell\ge1$ and a set $F\subseteq G$. Write $w=C_1\cdots C_{u+1}$ and, for each $i\in[u+1]$, let $\mathcal I_i$ be the family of nonempty intervals $I$ of $w$ with $|I|\le\ell m$ whose last color lies in $C_i$. Let $E_i=\{\sigma(I)=1\text{ for some }I\in\mathcal I_i\}$. For $i=1$, also include in $E_1$ the event that $\sigma(w')\in F$ for some nonempty initial segment $w'$ of $B_1$.

The following proposition shows that the $m$-sets can be chosen so that every distinguished set is good and all the events $E_i$ have small probability.

For each family $\mathcal H$, we prescribe $|\mathcal H|/m$ positions, either none or half of which are distinguished.
\begin{proposition}\label{prop:placement}
Fix $\varepsilon>0$ and positive integers $D,q,C,\ell$. There exists $\theta>0$ such that the following holds for sufficiently large $n$. Let $\mathcal B$ be a collection of color-disjoint blocks of total length at most $n$, partitioned into at most $q$ families satisfying Lemma~\ref{lem:block-partition} with common $D,m,\Delta$. Assume that each $g\in G$ is a nonempty interval product in at most $\Delta$ blocks of $\mathcal B$.

Let $N_*$ be the minimum family size and $\xi>0$. Suppose that $\mathbb E\|\nu_U\|_2^2\le3\xi$ for a uniform $m$-set $U$ of each family with distinguished positions, and that $|B|\le Cm$, $m(\Delta+1)|F|=o(N_*)$,
\[
\Pr(B\text{ is not a path ordering})\le\theta\quad\text{and}\quad \max_{g\in G}\Pr(\sigma(B)=g)\le200\xi.
\]
Then there is an assignment of disjoint $m$-sets to the prescribed positions such that every distinguished set is good and, for all $i\in[u+1]$,
\[
\Pr(E_i)\le\varepsilon\quad\text{and}\quad \max_{g\in G}\Pr(\sigma(B_i)=g)\le200\xi.
\]
\end{proposition}

\begin{proof}
Let $W=\ell+4$, $k_0=CW$, and let $\delta_0$ be as in Lemma~\ref{lem:local-assignment}. Choose $0<\delta<4^{-k_0}\delta_0$ and $0<\theta<\varepsilon\delta/4$. Independently partition each family uniformly into indexed $m$-sets, and denote the resulting partition by $\mathcal P=(U_a)_a$. By Lemma~\ref{lem:block-partition}, the event $\mathcal G=\{\beta(U_a)\le\theta\text{ for all }a\}$ satisfies
\[
\Pr(\mathcal G)\ge\exp(-O(m\Delta)).
\]
Moreover, if $Y$ denotes the proportion of good sets in a family with distinguished positions, then Markov's inequality gives $\mathbb EY\ge197/200$.

Let $\pi$ be a uniform assignment of the indices to their prescribed positions within each family. Since $|C_i|\ge|X_{i-1}|\ge m$ for $2\le i\le u+1$, the event $E_i$ depends only on the choices in the parts indexed by $I_i=[i-W+1,i]\cap[u]$, and on $B$ if $i=u+1$. Let $V_i$ be the set of positions in these parts, and write $f_i=f_i(\mathcal P,\pi)=\Pr(E_i\mid\mathcal P,\pi)$ and $H_i=\{f_i>\varepsilon\}$. Define
$
Z_i=\Pr_\pi(H_i)$ and $Z_{i,x,a}=\Pr_\pi(H_i\mid\pi(x)=a)$,
where the former is defined for $i\in\{1,u+1\}$ and the latter whenever $2\le i\le u$, $x\in V_i$ and $\Pr_\pi(\pi(x)=a)>0$.

We claim that
\begin{align}
\mathbb E[f_i\mid U_a=U,\pi(x)=a]&\le\beta(U)+O(m^2\Delta/N_*), &&2\le i\le u,\label{eq:placement-interior}\\
\mathbb Ef_i&\le\theta+O((m^2+m|F|)\Delta/N_*), &&i\in\{1,u+1\}.\label{eq:placement-boundary}
\end{align}
For \eqref{eq:placement-interior}, the blocks of $U$ appear in a uniform relative order, so the probability that some nonempty interval using only blocks of $U$ has product $1$ is at most $\beta(U)$. For every other interval, condition on the assignment of indices, the sample sizes and the positions occupied by each indexed set. Expose all blocks meeting the interval except one outside $U$. The condition that the interval has product $1$ determines an interval product in the remaining block, leaving at most $\Delta$ of the $N_*-O(m)$ available blocks. Summing over the $O(m^2)$ intervals proves \eqref{eq:placement-interior}. The same argument proves \eqref{eq:placement-boundary}, since the probability of a closed subwalk contained in $W(B)$ is at most $\theta$, while the probability that a nonempty prefix of $B_1$ has product in $F$ is $O(m|F|\Delta/N_*)$.

Since $m^2\Delta/N_*=o(1)$ and $m|F|\Delta/N_*=o(1)$, Markov's inequality gives $\mathbb EZ_i\le\delta/2$ and $\mathbb E[Z_{i,x,a}\mid U_a=U]\le\delta/2$ whenever $\beta(U)\le\theta$.

Generate $\mathcal P$ by independent uniform permutations of the families. A transposition affects at most two indexed sets and hence changes each of $Y,Z_i,Z_{i,x,a}$ by $O(k_0m/N_*)$; for $Z_{i,x,a}$, we condition on $U_a=U$ and consider only transpositions outside $U$. Exposing the permutations one position at a time, Azuma's inequality gives, for every fixed $\gamma>0$,
\[
\Pr(|Z-\mathbb EZ|>\gamma)\le2\exp\left(-\Omega\left(\frac{N_*^2}{nm^2}\right)\right)=\exp(-\Omega(n^{3/10})),
\]
where $Z$ is any of the above random variables, with the corresponding conditioning for $Z_{i,x,a}$. Taking a union bound over the $O(n^2)$ choices of indices for these random variables, we obtain
\begin{align*}
\Pr\big(\exists i:Z_i>\delta\text{ or }\exists(i,x,a):Z_{i,x,a}>\delta,\ \beta(U_a)\le\theta\text{ or }\exists Y<3/4\big)
\le\exp(-\Omega(n^{3/10}))=o(\Pr(\mathcal G)),
\end{align*}
as $m\Delta=O(n^{1/4}\log n)$. Thus we may fix $\mathcal P$ such that $\beta(U_a)\le\theta$ for every $a$, all the above probabilities $Z_i,Z_{i,x,a}$ are at most $\delta$, and $Y\ge3/4$ for every family with distinguished positions.

In each such family, choose half of its indexed sets, all good, and assign them uniformly to the distinguished positions, assigning the remaining sets uniformly to the other positions. Retain the original uniform assignments for families without distinguished positions. Since $|V_i|\le k_0$, the probability of any assignment on $V_i$ under the new distribution is at most $4^{k_0}$ times its original probability. The same bound holds conditional on $\pi(x)=a$ whenever this event has positive probability under the new distribution. Hence
$
\Pr_\pi(H_i)\le4^{k_0}\delta<\delta_0,$ $\Pr_\pi(H_i\mid\pi(x)=a)\le4^{k_0}\delta<\delta_0$,
where the second inequality is required only for $2\le i\le u$. As each class has size at least $N_*/(2m)\to\infty$, Lemma~\ref{lem:local-assignment} gives an assignment avoiding all $H_i$.

Finally, by Cauchy--Schwarz inequality, for every $i\in[u]$ and $g\in G$,
\[
\Pr(\sigma(B_i)=g)=\sum_{h\in G}\nu_{U_{i,1}}(h)\nu_{U_{i,2}}(h^{-1}g)\le\|\nu_{U_{i,1}}\|_2\|\nu_{U_{i,2}}\|_2\le200\xi.
\]
The same bound holds for $B_{u+1}=B$ by assumption.
\end{proof}

\FloatBarrier

\section{A sufficient condition in terms of return probabilities}\label{sec:return}

Throughout this section, let $S\subseteq G\setminus\{1\}$ have size $n$ and let $\log(2n)\le t\le n^{1/4}$ be an integer. Set $Q=\sum_{g\in G}\eta(g)L_g$, $m=1024t$, $K=10^7$ and $\xi=p_t+n^{-3}$, so $p_t=\|Q\|_{2t}^{2t}$ and $m^3/n=o(1)$. For each $m$-set $U\subseteq S$, let $j=m/4+X$, where $X\sim\operatorname{Bin}(m/4,1/2)$, and choose a uniformly random ordered sequence of $j$ distinct elements of $U$. Write $\nu_U$ for its product distribution. We assume throughout that $n$ is sufficiently large.

\begin{lemma}\label{lem:return-samples}
For every $J\subseteq S$ with $|J|\le(K+4)m$, a uniform $m$-subset $U$ of $S\setminus J$ satisfies $\mathbb E\|\nu_U\|_2^2\le3\xi$.
\end{lemma}

\begin{proof}
Let $Y_1,\ldots,Y_{2t}$ be independent uniform elements of $S$ and let $e_1,\ldots,e_{2t}$ be independent uniform elements of $\{0,1\}$, independent of the $Y_i$. Since $\mathbb E L_{Y_i^{e_i}}=Q$, H\"older's inequality for Schatten norms gives, for every $a_0,\ldots,a_{2t},x\in G$,
\begin{equation}\label{eq:return-product}
\Pr(a_0Y_1^{e_1}a_1\cdots Y_{2t}^{e_{2t}}a_{2t}=x)
=\tau(L_{a_0}QL_{a_1}\cdots QL_{a_{2t}x^{-1}})
\le\|Q\|_{2t}^{2t}=p_t.
\end{equation}
Now suppose that $Y_1,\ldots,Y_{2t}$ form a uniform ordered sample of $S\setminus D$, where $D\subseteq S$ and $|D|\le(K+5)m$. By Lemma~\ref{lem:ordered-color-exposure}(i), the probability in \eqref{eq:return-product} is at most $2p_t$, since $n^{2t}/(n-|D|)_{2t}=\exp(O_K(m^2/n))\le2$.
Choose a uniformly random sequence $s_1,\ldots,s_m$ of distinct colors from $S\setminus J$ and let $U=\{s_1,\ldots,s_m\}$. Independently of the colors, choose two independent uniform ordered $m/2$-samples of $[m]$. In each sample, keep the first $m/4$ entries and retain each remaining entry independently with probability $1/2$. The colors at the retained positions, taken in their sampled order, form two words. Conditional on $U$, their products are independent and each has distribution $\nu_U$. Hence the probability that the two products coincide is $\mathbb E\|\nu_U\|_2^2$.

The expected number of positions among the last $m/4$ entries of the first sample that do not appear in the second is $m/8=128t$. By the Chernoff bound for the hypergeometric distribution, there are at least $64t$ such positions with probability at least $1-e^{-16t}\ge1-n^{-3}$. In this case, condition on the two samples, choose $2t$ such positions, and expose the colors and retention decisions at all other positions. Equality of the two products then reduces to an equation of the form in \eqref{eq:return-product}, where the unexposed colors form a uniform ordered sample of $S\setminus D$ with $|D|\le|J|+m\le(K+5)m$. Hence $\mathbb E\|\nu_U\|_2^2\le2p_t+n^{-3}\le3\xi$.
\end{proof}

Fix $\varepsilon=800^{-6}$ and let $\vartheta$ be given by Proposition~\ref{prop:placement} for this $\varepsilon$, with $D=q=1$, $C=4$ and $\ell=8$. Choose $h\in[Km,(K+4)m)$ such that $4m\mid n-h$, and write $n-h=4rm$. Given $J\subseteq S$ of size $h$ and disjoint $m$-sets $U_1,U_2\subseteq J$, let $B$ be the concatenation of independently sampled words from $U_1,U_2$. Let $J_B=J\setminus c(W(B))$, $H=|J_B|$ and, conditional on $B$, let $Z$ be a uniform ordering of $J_B$. In particular, $(K-1)m\le H<h$.

\begin{lemma}\label{lem:return-reserve}
There exist $J,U_1,U_2$ as above such that
\begin{align}
 \max_{x\in G}\Pr(\sigma(B)=x)&\le200\xi,\qquad \Pr(W(B)\text{ is not a path})\le\vartheta,\label{eq:return-terminal}\\
 \mathbb E\sum_{j=1}^{H-1}M_{6m}(\lambda_{j,J_B})&\le\frac1{16},\qquad \Pr(W(Z)\text{ is not a path})\le\frac1{32}.\label{eq:return-unused}
\end{align}
\end{lemma}

\begin{proof}
Choose $J$ uniformly, and take a uniformly random ordered pair of disjoint $m$-sets $U_1,U_2\subseteq J$. Conditional on $H$, the set $J_B$ is a uniform $H$-subset of $S$. Each of $B,Z$ is a uniform ordered sample of $S$ conditional on its length. Exposing all but one color in each interval yields $\Pr(W(B)\text{ is not a path})+\Pr(W(Z)\text{ is not a path})=O(h^2/(n-h))=o(1)$.

By Cauchy--Schwarz inequality, $M_a(\lambda)\le\sqrt a\|\lambda\|_2$. Lemma~\ref{lem:ordered-color-exposure}(iii) gives $\mathbb E[M_{6m}(\lambda_{j,J_B})\mid H]\le\allowbreak\sqrt{6m/\binom Hj}+\sqrt{6m/(n-H+1)}$. Using $\sum_{j=1}^{H-1}\binom Hj^{-1/2}\le5/\sqrt H$ for large $H$ (separate $j=1,2,H-2,H-1$), we obtain
\[
 \mathbb E\left[\sum_{j=1}^{H-1}M_{6m}(\lambda_{j,J_B})\;\middle|\;H\right]\le5\sqrt{\frac{6m}{H}}+H\sqrt{\frac{6m}{n-H+1}}<\frac1{100}.
\]
By Lemma~\ref{lem:return-samples}, $\mathbb E\|\nu_{U_i}\|_2^2\le3\xi$ for $i=1,2$. The probability that either $\|\nu_{U_i}\|_2^2>200\xi$ or one of the three other required bounds fails is at most $6/200+16/100+o(1)<1$, by Markov's inequality. Fix $J,U_1,U_2$ satisfying all these bounds. By Cauchy--Schwarz inequality, $\Pr(\sigma(B)=x)=(\nu_{U_1}*\nu_{U_2})(x)\le\|\nu_{U_1}\|_2\|\nu_{U_2}\|_2\le200\xi$.
\end{proof}

For an integer $r\ge1$, consider independent choices $Y_i=(B_i,X_i)$ for $i\in[r]$ and $Y_{r+1}=B_{r+1}$, where $m/2\le|B_i|\le m$ for $i\in[r+1]$ and $|X_i|=4m-|B_i|$ for $i\in[r]$. Let $X_0$ be empty, $C_i=B_iX_{i-1}$ and $V=W(C_1\cdots C_{r+1})$. Write $\Pr_0$ for the probability distribution of these choices. Let $F_i$ be the event that a nonempty closed subwalk of length at most $8m$ ends at a noninitial position of $C_i$.

\begin{lemma}\label{lem:return-path}
Suppose that $V$ is always rainbow on colors of $S$ and that $mn\xi\le10^{-4}$. Suppose further that $\Pr_0(F_i)\le\varepsilon$ and $\max_{x\in G}\Pr_0(\sigma(B_i)=x)\le200\xi$ for every $i\in[r+1]$. Then there is a distribution $\Pr$ under which $V$ is a rainbow path and, for every $i\in[r+1]$, every set $\mathcal A$ of possible values of $Y_i$, and every choice of $y_1,\ldots,y_{i-1}$ with $\Pr(Y_1=y_1,\ldots,Y_{i-1}=y_{i-1})>0$,
\begin{equation}\label{eq:return-domination}
 \Pr(Y_i\in\mathcal A\mid Y_1=y_1,\ldots,Y_{i-1}=y_{i-1})\le 2\Pr\nolimits_0(Y_i\in\mathcal A).
\end{equation}
\end{lemma}
\begin{proof}
Write $\mathcal H_i=\sigma(Y_1,\ldots,Y_i)$, with $\mathcal H_0$ trivial. Since $7m/2\le |C_i|\le9m/2$ for $i\ge2$ and $|C_1|\le m$, the event $F_s$ depends only on the choices indexed by $I_s=[\max\{1,s-4\},s]$.

Choose $Y_1,\ldots,Y_{r+1}$ successively, maintaining $\Pr_0(F_s\mid\mathcal H_i)\le\varepsilon 800^{|I_s\cap[i]|}$ for every $s$. At step $i$, only the requirements with $i\in I_s$ can change. For each such $s$, Markov's inequality bounds the probability of violating the new bound by $1/800$, so these requirements exclude probability at most $5/800$. Since $\varepsilon 800^5<1$, they ensure that no $F_s$ occurs.

Call a closed subwalk \emph{long} if it has more than $8m$ edges. Let $L_i$ be the event that a long closed subwalk ends at a proper nonempty prefix of $B_i$. Before step $i$, require $\Pr_0(L_i\mid\mathcal H_{i-1})\le1/5$, as holds trivially for $i=1$. Excluding $L_i$ then costs at most $1/5$. Every other long closed subwalk ending at a noninitial position of $C_i$ starts before $C_i$ and ends after $B_i$ or at its end. Write $p$ for the initial vertex of $C_i$. If the subwalk starts at $v$ and ends after a prefix $w$ of $X_{i-1}$, possibly empty, then $\sigma(B_i)=p^{-1}v\sigma(w)^{-1}$. Given $\mathcal H_{i-1}$, there are at most $n$ choices for $v$ and at most $4m+1$ choices for $w$. Thus the probability of such a subwalk is at most $200n(4m+1)\xi$.

For $i\le r$, condition on $\mathcal H_{i-1}$ and $B_{i+1}$. Since $|C_i|+|B_{i+1}|\le 11m/2<8m$, every long closed subwalk ending at a proper nonempty prefix $w$ of $B_{i+1}$ starts before $C_i$. If $v$ is its starting vertex, then $p\sigma(B_i)\sigma(X_{i-1})\sigma(w)=v$, which determines $\sigma(B_i)$. There are at most $n$ choices for $v$ and at most $m$ choices for $w$. By independence, each pair contributes at most $200\xi$, so $\Pr\nolimits_0(L_{i+1}\mid\mathcal H_{i-1},B_{i+1})\le 200mn\xi$. Let $q_i=\Pr\nolimits_0(L_{i+1}\mid\mathcal H_i)$. Averaging over $B_{i+1}$ gives $\mathbb E_0[q_i\mid\mathcal H_{i-1}]=\Pr\nolimits_0(L_{i+1}\mid\mathcal H_{i-1})\le 200mn\xi$, and hence $\Pr\nolimits_0(q_i>1/5\mid\mathcal H_{i-1})\le 1000mn\xi$ by Markov's inequality.

At each step the excluded choices have total probability at most $5/800+1/5+200n(4m+1)\xi+1000mn\xi<1/2$. Sampling $Y_i$ according to $\Pr_0$ conditional on the remaining choices gives \eqref{eq:return-domination}. The resulting walk is rainbow and contains no nonempty closed subwalk, so it is a path.
\end{proof}

Call the noninitial positions of $C_2,\ldots,C_r$ \emph{interior}. Index each such position by a triple $\gamma=(i,a,j)$, where $i$ is the segment index. For $a=0$, the position is at the end of a proper nonempty prefix of $B_i$ of length $j$. For $a=1$, it is reached after $B_i$ and the first $j$ colors of $X_{i-1}$, with $j=0$ allowed. There are at most $(5m+1)r$ possible indices. Write $v_\gamma$ for the vertex at position $\gamma$ and interpret $\{v_\gamma=x\}$ as the event that this position exists and its vertex is $x$.

\begin{lemma}\label{lem:return-vertices}
Under the assumptions and conclusion of Lemma~\ref{lem:return-path}, $\Pr(v_\gamma=x)\le800\xi$ for every interior position $\gamma$ and $x\in G$.
\end{lemma}

\begin{proof}
At or after the end of $B_i$, condition on the choices through $i-1$. The vertex has the form $a\sigma(B_i)b$ with $a,b$ fixed, and \eqref{eq:return-domination} gives probability at most $400\xi$. For a proper prefix of $B_i$, condition on the choices through $i-2$ and replace the next two choices by their independent distributions under $\Pr_0$, at a cost of four. Fixing $Y_i$, the vertex is a fixed left and right translate of $\sigma(B_{i-1})$. This gives the bound $800\xi$.
\end{proof}

\begin{proposition}\label{prop:lazy}
There are absolute constants $c>0$ and $n_0$ such that the following holds. Let $S\subseteq G\setminus\{1\}$ have size $n\ge n_0$. If $\log(2n)\le t\le n^{1/4}$ is an integer with $ntp_t\le c$, then $S$ has a valid ordering.
\end{proposition}

\begin{proof}
Choose $J,U_1,U_2$ by Lemma~\ref{lem:return-reserve}. Apply Proposition~\ref{prop:placement} to the $n-h\ge n^{9/10}$ singleton blocks of $S\setminus J$, with $r$ parts of four $m$-sets, two distinguished in each, and $D=q=\Delta=1$, $C=4$, $\ell=8$ and $F=\varnothing$. Lemma~\ref{lem:return-samples} and \eqref{eq:return-terminal} verify its hypotheses. We obtain independent choices $Y_i$ as in Lemma~\ref{lem:return-path}, with $B_{r+1}=B$. Since $mn\xi=1024ntp_t+o(1)\le10^{-4}$ for sufficiently small $c$, that lemma gives a distribution $\Pr$ under which $V$ is a rainbow path with color set $S\setminus J_B$.

Prepend a uniform ordering $Z$ of $J_B$, chosen independently of the other words given $B$. For $1\le j<H$, let $z_j$ be the product of its last $j$ colors. A repeated nonempty partial product requires either that $W(Z)$ is not a path or that some $z_j^{-1}$ is a noninitial vertex of $V$. Conditional on the chosen words, $z_j$ has distribution $\lambda_{j,J_B}$. Since $|C_1|+|C_{r+1}|\le11m/2<6m$, \eqref{eq:return-domination} and \eqref{eq:return-unused} bound the probability of the first event or an intersection with either of these segments by $2/32+2/16$.

Replace the last choice $B$ by its independent distribution under $\Pr_0$, at a cost of two by \eqref{eq:return-domination}. For fixed $B$, each $j<H$ and each interior position $\gamma$, Lemma~\ref{lem:return-vertices} bounds the collision probability by $\sum_{x\in G}\Pr(v_\gamma=x)\lambda_{j,J_B}(x^{-1})\le800\xi$. Summing over $j<h$ and the at most $(5m+1)r\le2n$ indices $\gamma$ and restoring the factor of two gives at most $3200nh\xi$. As $h<(K+4)m$, taking $c$ sufficiently small yields $2/32+2/16+3200nh\xi<1$. Thus $ZC_1\cdots C_{r+1}$ is valid with positive probability.
\end{proof}

\FloatBarrier

\section{Large return probabilities and group structure}\label{sec:local-model}

For $D\subseteq G$ and $g\in G$, write $b_g(D)=|\{x\in D:xg\notin D\}|$. Thus, $b_s(D)$ counts the edges of color $s$ leaving $D$. The following lemma follows from the cut argument of Kuang and Wang~\cite[Lemma~8.3]{KuangWang}.
\begin{lemma}\label{lem:color-boundary}
Suppose $D\ne\varnothing$, $B\subseteq G$, $\beta\ge0$ and $b_s(D)\le\beta|D|$ for every $s\in B$. Let $A=\{1\}\cup B\cup B^{-1}$. If $k\ge1$ is an integer and $k\beta<1$, then $|A^k|\le |D|/(1-k\beta)$.
\end{lemma}

\begin{proof}
For every $a\in A$, we have $b_a(D)\le\beta|D|$, since $b_{s^{-1}}(D)=b_s(D)$. Given $g=a_1\cdots a_k\in A^k$, follow this word from each vertex of $D$. At most $b_{a_i}(D)$ walks leave $D$ for the first time at step $i$. Hence $|\{x\in D:xg\in D\}|\ge(1-k\beta)|D|$. Summing over $g\in A^k$ gives $|A^k|(1-k\beta)|D|\le |D|^2$.
\end{proof}

Let $S\subseteq G\setminus\{1\}$ have size $n$, and let $\mu$ be uniform on $S$. Fix $c,c_0>0$ and set $t=\lceil n^{8\cdot10^{-8}}\rceil$. Throughout this section, suppose that $\theta$ is a symmetric probability measure with $\theta\ge c_0\mu$, that $P=\sum_g\theta(g)R_g$ is positive semidefinite, and that $p_t:=\theta^{*t}(1)\ge c/(nt)$.

\begin{lemma}\label{lem:large-return-ball}
For sufficiently large $n$, there exist $S_0\subseteq S$ with $|S\setminus S_0|\le nt^{-1/12}$ and an integer $k=\Theta_{c,c_0}(t^{5/12}/\sqrt{\log(2n)})$ such that, for $A=\{1\}\cup S_0\cup S_0^{-1}$, we have $|A^k|\le8/p_t$.
\end{lemma}

\begin{proof}
Write $p_i=\theta^{*i}(1)$ for $i\ge0$. As $P$ is a positive semidefinite contraction, $p_i=\int_0^1x^i\,d\sigma(x)$ for its spectral measure $\sigma$ at $\delta_1$. Hence $(p_i)$ is nonincreasing and log-convex. For $m=\lfloor t/3\rfloor$, we have $p_{2m}\ge c/(nt)$ and $1-p_{2m+1}/p_{2m}\le1-p_{2m}^{1/(2m)}\le\log(nt/c)/(2m)=O_c(\log(2n)/t)$.

Let $h=\theta^{*m}$ and $\mathcal E(f)=\tfrac12\sum_g\theta(g)\|R_gf-f\|_2^2$. By symmetry, $\|h\|_2^2=p_{2m}$ and $\mathcal E(h)=p_{2m}-p_{2m+1}$. Set $f=(h-p_{2m}/4)_+$. Since $\|h\|_1=1$, we have $|\operatorname{supp}(f)|\le4/p_{2m}$ and $\|h-f\|_2^2\le p_{2m}/4$. Thus $\|f\|_2\ge\|h\|_2/2$ and $\mathcal E(f)\le\mathcal E(h)=O_c(\|f\|_2^2\log(2n)/t)$.

For $u\ge0$, let $D_u=\{x:f(x)^2>u\}$. Then $\int_0^\infty|D_u|\,du=\|f\|_2^2$ and, by Cauchy--Schwarz,
\[
\int_0^\infty\sum_g\theta(g)|D_ug\triangle D_u|\,du
=\sum_g\theta(g)\|R_g(f^2)-f^2\|_1
\le2\|f\|_2\sqrt{2\mathcal E(f)}.
\]
Since $|D_ug\triangle D_u|=2b_g(D_u)$ and $\theta\ge c_0\mu$, some nonempty level set $D$ satisfies $|D|\le4/p_t$ and $n^{-1}\sum_{s\in S}b_s(D)\le C|D|\sqrt{\log(2n)/t}$, where $C=C(c,c_0)$. Let $\delta=t^{-1/12}$, $\beta=C\delta^{-1}\sqrt{\log(2n)/t}$ and $S_0=\{s\in S:b_s(D)\le\beta|D|\}$. Markov's inequality gives $|S\setminus S_0|\le\delta n$. For $k=\lfloor1/(2\beta)\rfloor=\Theta_{c,c_0}(t^{5/12}/\sqrt{\log(2n)})$, Lemma~\ref{lem:color-boundary} gives $|A^k|\le2|D|\le8/p_t$.
\end{proof}

We next use the small ball in Lemma~\ref{lem:large-return-ball} to obtain a local description by Euclidean isometries.

\begin{proposition}\label{prop:model}
Let $S_0,A,k$ be as in Lemma~\ref{lem:large-return-ball} and $L=\langle A\rangle$. There exist an integer $r_0\le k$ with $r_0=\Omega(\sqrt k)$ and surjective homomorphisms $\pi\colon\widehat L\to L$ and $j\colon\widehat L\to\mathcal C$ with the following properties.
\begin{enumerate}
\item[(i)] $\widehat L=\langle\widehat A\rangle$, where $\widehat A=\{\widehat a:a\in A\}$ and $\pi(\widehat a)=a$. For some absolute $c_1>0$, every relation $a_1\cdots a_\ell=1$ of length $\ell\le c_1r_0$ on $A$ also holds on the corresponding generators of $\widehat L$.
\item[(ii)] $\mathcal C\le\mathbb R^d\rtimes F$ is discrete and cocompact, where $d\in\{0,1,2\}$ and $F\le O(d)$. Also $\Lambda=\mathcal C\cap\mathbb R^d$ is a full lattice, $F\cong\mathcal C/\Lambda$, $F$ acts faithfully on $\Lambda$ and $|F|\le12$.
\item[(iii)] $|\ker j|\le|A^k|$. In particular, if $U\le\mathcal C$ is finite, then $Q_U=\pi(j^{-1}(U))$ has order at most $96/p_t$ and contains every $s\in S_0$ with $j(\widehat s)\in U$.
\end{enumerate}
\end{proposition}

\begin{proof}
By Lemma~\ref{lem:large-return-ball}, $|A^k|\le8/p_t$ and $|A|\ge(1-o(1))n$. Thus the ratio $|A^k|/(k^3|A|)$ is $O_{c,c_0}(t^{-1/4}(\log(2n))^{3/2})=o(1)$. If $A^k=L$, take $r_0=k$, $\widehat L=L$, $\widehat A=A$, $\pi=\mathrm{id}_L$, $\mathcal C=\{1\}$ and $j$ trivial. We may therefore assume $A^k\ne L$.

Apply Tessera and Tointon~\cite[Corollary~2.6]{TT} with generating set $A$, scale $k$, degree parameter $2$ and injectivity parameter $R=1$. This gives $\Omega(\sqrt k)\le r_0\le k$ and the group $\widehat L$ presented on $A$ by the relations of $L$ of length at most $\alpha r_0$, for an absolute $\alpha>0$. Its natural projection $\pi$ satisfies (i) with $c_1=\alpha$.

By parts (iii) and (iv) of the corollary, $\widehat L$ admits a Mal'cev--Losert progression $\widehat X\widehat P\subseteq\widehat A^{r_0}$ of dimension $d\le2$, with $1\in\widehat X$, on which $\pi$ is injective. By the definition of the progression and \cite[Theorem~1.4]{TT}, there is a surjection $j\colon\widehat L\to\mathcal C$ with $\ker j\subseteq\widehat P$. Here $\mathcal C$ is a discrete cocompact subgroup of $N\rtimes F$, where $N$ is a simply connected nilpotent Lie group of dimension $d$ and $F\le\operatorname{Aut}(N)$ is finite. Also $\Lambda=\mathcal C\cap N$ is a full lattice and $\mathcal C/\Lambda\cong F$.

Since $d\le2$, we have $N\cong\mathbb R^d$. The faithful action of $F$ on $\Lambda$ embeds $F$ in $\mathrm{GL}_d(\mathbb Z)$. Choosing an $F$-invariant inner product, we may take $F\le O(d)$. For $d=2$, the cyclic subgroup $F\cap\mathrm{SO}(2)$ has index at most two, and its generator has integral trace, hence order in $\{1,2,3,4,6\}$. It follows that $|F|\le12$ (also for $d\le1$), proving (ii).

Since $\ker j\subseteq\widehat X\widehat P$ and $\pi$ is injective there, $|\ker j|\le|A^{r_0}|\le|A^k|$. Every finite subgroup $U\le\mathcal C$ intersects $\Lambda$ trivially and hence embeds in $F$. Therefore $|Q_U|\le|j^{-1}(U)|=|\ker j||U|\le96/p_t$, and $j(\widehat s)\in U$ implies $s=\pi(\widehat s)\in Q_U$.
\end{proof}

\FloatBarrier

\section{Rainbow paths with prescribed linear part}\label{sec:planar}

Let $S_0\subseteq G$ be a set of at most $n$ colors, with isometries $z(s)=(v_s,U_s)$ of $\mathbb R^d$, where $d\le2$, assigned to its colors. Suppose that all $U_s$ lie in a finite group $F$ preserving a lattice of rank $d$, with $|F|\le12$. For a block $B=(s_1,\ldots,s_\ell)$, write $(y_i,V_i)=z(s_1)\cdots z(s_i)$, where $(y_0,V_0)=(0,I)$. Thus $V_i=V_{i-1}U_{s_i}$ and $y_i=y_{i-1}+V_{i-1}v_{s_i}$. We consider blocks with $V_\ell=I$, writing $z(B)=(T_B,I)$.

Fix $b>0$. We say that a collection of such blocks is of one \emph{type} if all blocks have the same length $\ell$ and there are isometries $(c_r,Q_r)$, $0\le r\le\ell$, such that every prefix of length $r$ of a block $B$ in the collection has model isometry $(c_r+e_{B,r},Q_r)$ with $\|e_{B,r}\|\le b\|T_B\|$. We will also require that for a given element of $G$, there are few blocks containing an interval with that product.

\begin{lemma}\label{lem:short-translation}
Let $E$ be a finite set of isometries of $\mathbb R^2$, each of finite order, whose linear parts preserve a common lattice of rank two. If $\langle E\rangle$ is infinite, then $\bigcup_{i=1}^6 E^i$ contains a nonzero translation.
\end{lemma}

\begin{proof}
Let $E^+=\{g\in E:\det U_g=1\}$ and $C=\langle U_g:g\in E^+\rangle$, where $U_g$ is the linear part of $g$. The trace argument in Proposition~\ref{prop:model} shows that $C$ is cyclic with $|C|\le6$.

Suppose first that $\langle E^+\rangle$ is infinite. Since the generators have finite order and $C$ is finite, there is a shortest positive word $g_1\cdots g_m$ in $E^+$ representing a nonzero translation. Let $P_i=U_{g_1}\cdots U_{g_i}$, with $P_0=I$. If $P_i=P_j$ for some $0\le i<j<m$, then $g_{i+1}\cdots g_j$ represents a translation. If it is nonzero, we contradict minimality; if it is zero, we may delete the interval. Thus $P_0,\ldots,P_{m-1}$ are distinct and $m\le |C|\le6$.

Suppose now that $\langle E^+\rangle$ is finite. If $R$ is a nontrivial rotation about $O$ and $J$ a reflection with $J(O)\ne O$, then $(RJ)^2$ is a nonzero translation: its linear part is $I$, and $(RJ)^2=1$ would give $JRJ=R^{-1}$, hence $J(O)=O$.

If $E^+$ contains such a rotation $R$, all of $\langle E^+\rangle$ fixes $O$. As $\langle E\rangle$ is infinite but its group of linear parts is finite, some reflection $J\in E$ has $J(O)\ne O$, giving $(RJ)^2\in E^4$.

Otherwise, every nonidentity element of $E$ is a reflection. Two distinct parallel axes give a nonzero translation in $E^2$. If there are no such axes, the axes intersect pairwise but have no common point. Choose two meeting at $O$ and a third, with reflection $J$, not containing $O$. The product $R$ of the first two reflections is a nontrivial rotation about $O$, so $(RJ)^2\in E^6$ is a nonzero translation.
\end{proof}

The bound of six is sharp in Lemma~\ref{lem:short-translation}. Take a rotation $U$ through $\pi/3$ preserving a triangular lattice and let $a=(0,U)$ and $b=(v,U)$ with $v$ a nonzero lattice vector. Both have order six. The product $ba^5$ is translation by $v$, whereas every positive word of length at most five has nonidentity linear part.

\begin{lemma}\label{lem:row-products}
Consider an array with at most six columns to be filled with distinct colors of $S_0$. Fix the first column and fill the remaining columns by independent uniform bijections from prescribed sets of colors to at most two disjoint classes of rows in each column. With probability $1-o(1)$, for every ordered list of distinct columns and every $g\in G$, the product of the colors in these columns, taken in the given order, is $g$ for only $O(\log(2n))$ rows.
\end{lemma}
\begin{proof}
If the list consists only of the first column, then at most one row has product $g$. Otherwise, condition on all columns except one randomly filled column in the list, and consider a class of $M$ rows in this column. For each row, the condition that the product is $g$ uniquely determines the color in the remaining column. Hence, for any $\ell$ distinct rows, the probability that all these rows have product $g$ is at most $1/(M)_\ell$. Thus, the probability that at least $\ell$ rows in this class have product $g$ is at most $\binom M\ell/(M)_\ell=1/\ell!$ if $\ell\le M$, and is zero otherwise. Since there are only a constant number of ordered lists of columns and at most $\sum_{i=1}^6 n^i$ possible products, taking $\ell=\lceil100\log(2n)\rceil$ and applying the union bound proves the lemma.
\end{proof}

\begin{lemma}\label{lem:translation-blocks}
All but $O(\log(2n))$ colors of $S_0$ can be partitioned into path orderings of length at most six with translation model products, in $O(1)$ types for some absolute $b>0$. For each type, all colors in its zero-translation blocks have the same model isometry, of finite order. For every $g\in G$, at most $O(\log(2n))$ blocks contain a nonempty interval of product $g$.
\end{lemma}

\begin{proof}
Identify $\mathbb R^d$ with a subspace of $\mathbb R^2$ and extend each $U_s$ by the identity on the orthogonal complement. For each color $s$ with $U_s=I$, take the singleton block $B=(s)$, so that $T_B=v_s$. These blocks form one type with $(c_0,Q_0)=(c_1,Q_1)=(0,I)$ and $b=1$. If $T_B=0$, then $z(s)=(0,I)$.

Fix a nonidentity rotation $U$. Since $U$ preserves a lattice of rank two, its order $r$ belongs to $\{2,3,4,6\}$. Among the colors with $U_s=U$, discard fewer than $2r$ so that the remaining number $N$ is divisible by $2r$. Suppose $N>0$ and write $k=N/r$. Choose a coordinatewise median $c$ of the vectors $v_s$, assigning ties so that each coordinate divides the colors into two equal halves. Opposite quadrants then contain equally many colors. Choose one quadrant from each opposite pair and select $k$ colors from their union, which has size $N/2$. Use these colors as the first entries of $k$ blocks. For each of the two chosen quadrants, select equally many colors from its opposite quadrant as were selected from the quadrant itself, and match the two sets by a uniform bijection to obtain the second entries. Partition the remaining colors into $r-2$ sets of size $k$. For each $j=3,\ldots,r$, assign the colors of the corresponding set to the $j$th positions by a uniform bijection. Take all these bijections independently.

Consider one of the resulting blocks $B$, and let $\delta$ be the diameter of its translation vectors. The vectors $x,y$ of its first two colors lie in opposite quadrants, so $\|x-c\|^2+\|y-c\|^2\le\|x-y\|^2\le\delta^2$. Thus every vector in $B$ lies within $2\delta$ of $c$. Move two colors with vectors $v,v'$ at distance $\delta$ to the first two positions and fix the order of the others. Both orders of the first two colors give linear part $U^r=I$, and their translation vectors differ by $(I-U)(v-v')$, of norm at least $\delta$ since $r\in\{2,3,4,6\}$. Choose the order with the larger translation norm. Then $\|T_B\|\ge\delta/2$, and the prefix isometry $(y_l,U^l)$ satisfies $\|y_l-\sum_{j=0}^{l-1}U^jc\|\le2l\delta\le24\|T_B\|$ for $0\le l\le r$. If $T_B=0$, every color in $B$ has isometry $(c,U)$, of order $r$. Figure~\ref{fig:rotation} illustrates the exchange when $U=-I$.

Now fix a reflection $U$. Choose orthogonal unit vectors $e,f$ with $Ue=e$ and $Uf=-f$, and write $v_s=t_se+u_sf$. Divide the colors with $U_s=U$ into the classes $t_s\ge0$ and $t_s<0$, discarding at most one color from each so that both classes have even size. Within each nonempty class, order the colors by $u_s$, breaking ties arbitrarily, and match the lower half to the upper half by a uniform bijection. Let $a$ be a median of the $u_s$ in this class. Each matched pair, taken in lower-to-upper order, forms a block $B$ with $T_B=(t_1+t_2)e+(u_1-u_2)f$. Since $|t_i|\le|t_1+t_2|$ and $u_1\le a\le u_2$, both vectors satisfy $\|v_i-af\|\le\|T_B\|$. The reference prefix isometries are therefore $(0,I),(af,U),(0,I)$. If $T_B=0$, both colors have isometry $(af,U)$, of order two.

It remains to choose the bijections. For each fixed $U$ and, in the reflection case, each sign class, Lemma~\ref{lem:row-products} allows us to choose them so that, for every ordered list of distinct original positions and every $g\in G$, the product of the colors in those positions equals $g$ in at most $O(\log(2n))$ blocks. Every nonempty interval after reordering a block corresponds to such a list. Since the blocks have length at most six and $|F|\le12$, summing over the lists and classes gives the same bound for all blocks together. Delete every block containing a nonempty interval of product $1$. This removes $O(\log(2n))$ colors and leaves only path orderings. The prefix estimates give $b=24$, with one type for each linear part except that each reflection contributes at most two types.
\end{proof}
\begin{figure}[tbp]
\centering
\begin{tikzpicture}[x=1.28cm,y=1.28cm]
  \draw[axisg] (-1.65,0) -- (2.6,0);
  \draw[axisg] (0,-1.4) -- (0,2.5);

  \node[gv,label=below left:$0$]       (o)  at (0,0)   {};
  \node[gv,label=above right:$v$]      (v)  at (2,1)   {};
  \node[gv,label=above right:$w$]      (w)  at (1,2)   {};
  \node[gv,label=below right:$v-w$]    (ab) at (1,-1)  {};
  \node[gv,label=left:$w-v$]           (ba) at (-1,1)  {};

  \draw[edgeA] (o) -- node[el,below right] {$a$} (v);
  \draw[edgeB] (v) -- node[el,pos=.32,right] {$b$} (ab);
  \draw[edgeB] (o) -- node[el,above left] {$b$} (w);
  \draw[edgeA] (w) -- node[el,pos=.32,above left] {$a$} (ba);
\end{tikzpicture}
\caption{Exchanging the half-turns $z(a)(x)=v-x$ and $z(b)(x)=w-x$. The paths show the images of $0$ under successive prefixes. The orders $ab$ and $ba$ give translations by $v-w$ and $w-v$, respectively.}
\label{fig:rotation}
\end{figure}
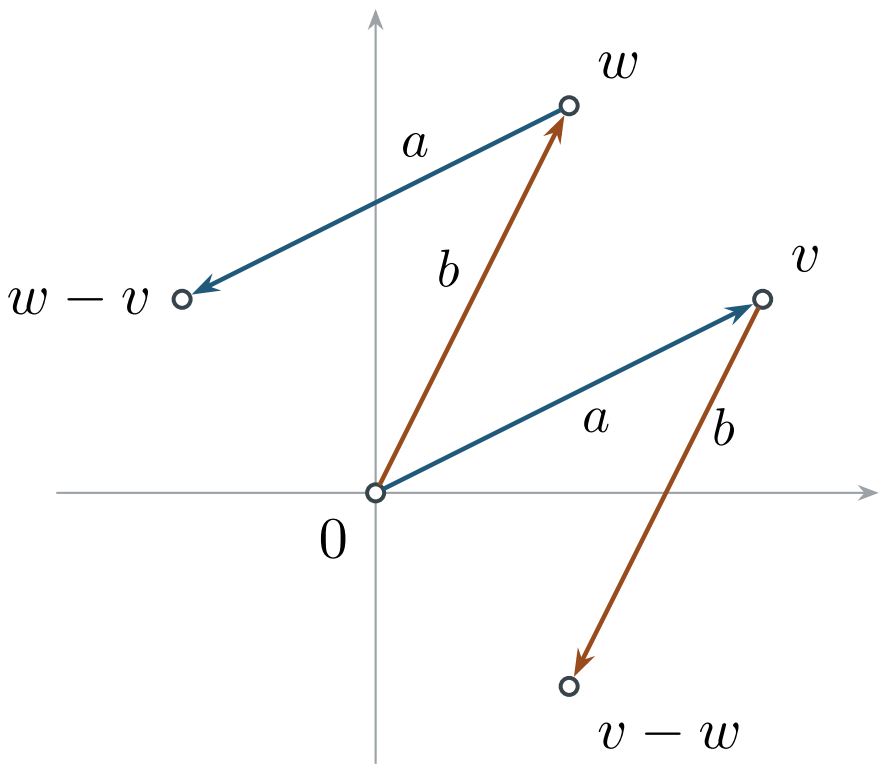
\begin{lemma}\label{lem:planar}
Let $(G,S,S_0)$ range over a sequence with $G$ finite, $S_0\subseteq S\subseteq G$, $n=|S|\to\infty$ and $|S\setminus S_0|=O(n^{1-\epsilon})$ for some fixed $\epsilon>0$. Under the assumptions on $z(s)$ above, at least one of the following holds along a subsequence.
\begin{enumerate}
\item[(i)] Some finite subgroup $H\le\langle z(S_0)\rangle$ contains $z(s)$ for $n-o(n)$ colors $s\in S_0$.
\item[(ii)] There is a family of color-disjoint blocks as in Lemma~\ref{lem:translation-blocks}, covering all but $O(n^{1-\epsilon}+\log(2n))$ colors of $S$, with $\Omega(n)$ blocks of nonzero translation.
\end{enumerate}
\end{lemma}

\begin{proof}
Apply Lemma~\ref{lem:translation-blocks}. If $\Omega(n)$ blocks have nonzero translation along a subsequence, (ii) holds. Otherwise, only $o(n)$ blocks have nonzero translation. Index the boundedly many types and pass to a subsequence so that their lengths are fixed and the proportion (relative to $n$) of zero-translation blocks of each type converges. Call a type frequent if its limit is positive. All but $o(n)$ colors now belong to zero-translation blocks of frequent types. Let $E$ be the set of the corresponding finite-order isometries. If $\langle E\rangle$ is finite infinitely often, (i) holds along that subsequence. Otherwise, assume $\langle E\rangle$ is infinite.

By Lemma~\ref{lem:short-translation}, a positive word $W$ of length at most six in $E$ represents a nonzero translation. Assign to each position a frequent type with the required isometry, and pass to a subsequence on which this list of types is fixed.

Choose a sufficiently small constant $\gamma>0$ and let $M=12\lfloor\gamma n/12\rfloor$. For each type of length $r$ occurring $h$ times in $W$, select $Mh/r$ zero-translation blocks. Here $r\in\{1,2,3,4,6\}$ divides $12$, and each frequent type has $\Omega(n)$ available blocks. Distribute their colors among the $h$ prescribed columns of size $M$. Fix the first column and permute the others independently and uniformly. By Lemma~\ref{lem:row-products}, the bijections can be chosen so that each product occurs in at most $O(\log(2n))$ of the new rows as an interval product. Delete the rows having product $1$ on a nonempty interval. The remaining $M-O(\log(2n))$ rows form a new type of path orderings with the exact model prefixes of $W$ and a common nonzero translation. Together with the unselected blocks they give (ii).
\end{proof}

\FloatBarrier

\section{Joining color-disjoint paths in the Cayley digraph}\label{sec:ordering}

We now concatenate left translates of the short paths from Section~\ref{sec:planar}. Let $\eta=10^{-10}$, and fix $b,c,\epsilon>0$ and positive integers $D,q$. Let $G$ be a finite group, $S\subseteq G\setminus\{1\}$ with $|S|=n$, and $S_0\subseteq S$. Let $R,k$ be integers with $n^{100\eta}\le R\le k$ and $|A^k|\le n^2$, where $A=\{1\}\cup S_0\cup S_0^{-1}$. Suppose that each $s\in S_0$ is assigned an isometry $z(s)$ of $\mathbb R^d$, where $d\le2$, satisfying the following local condition: $z(w)=z(w')$ whenever $\sigma(w)=\sigma(w')$ and $w,w'$ use colors of $S_0$ in either direction and have length at most $R$.

\begin{proposition}\label{prop:order-blocks}
Suppose that a collection of color-disjoint blocks on $S_0$ covers all but $O(n^{1-\epsilon})$ colors of $S$ and has the following properties.
\begin{enumerate}
\item[(i)] Each block $B$ is a path ordering of length at most $D$ and satisfies $z(B)=(T_B,I)$. At least $cn$ blocks have $T_B\ne0$.
\item[(ii)] The blocks are partitioned into at most $q$ types (as in Section~\ref{sec:planar}, with constant $b$).
\item[(iii)] For every $g\in G$, at most $\Delta=O(\log(2n))$ blocks contain a nonempty interval of product $g$ in $G$.
\end{enumerate}
Then $S$ has a valid ordering for all sufficiently large $n$.
\end{proposition}

By the local condition, the model isometry of an element represented by a word of length at most $R$ is well defined. In contrast to \cite[Section~4]{KuangWang}, where short paths are inserted into a random ordering of a dissociated set, we group the paths according to their model translations. Proposition~\ref{prop:prepare-blocks} gives a partition controlling short subwalks, and Proposition~\ref{prop:scale-intersections} bounds intersections with earlier vertices.

\subsection{Partitioning the paths}

Assume the hypotheses of Proposition~\ref{prop:order-blocks} throughout the section, and let $a=n^{\eta}$, $Q=\log(2n)$ and $m=512\lceil Q\rceil$. A family of positive scale $L$ consists of blocks of the same type whose translation vectors have norms in $[L,aL)$ and satisfy $\langle T,e\rangle\ge\|T\|/2$ for a fixed unit vector $e$. A family of scale zero consists of blocks of the same type with zero translation.

\begin{lemma}\label{lem:scale-families}
There exist an integer $n^{1-10\eta}\le N_*\le n$ and at most $q_1=O_{D,q,\eta}(1)$ pairwise disjoint families, each of size at least $N_*-4m$, whose blocks use all but $O(N_*/Q^6+m)$ colors of $S$. The positive-scale families have sizes divisible by $4m$ and together contain at least $cn-o(n)$ blocks. The remaining families have sizes divisible by $m$.
\end{lemma}

\begin{proof}
Partition the nonzero translations into at most six cones of angle at most $\pi/3$ from their axes. Within each cone divide by type and by the intervals $[a^j,a^{j+1})$, $j\in\mathbb Z$. Divide the zero translations by type.

To bound the number of families, it suffices to bound the number of occupied norm intervals in each cone. Otherwise in a fixed cone we could choose $D_1=\lceil6/\eta\rceil$ blocks from every other nonempty norm interval, so successive translation norms increase by a factor greater than $a$. Their sums with coefficients in $[0,\lfloor\sqrt a\rfloor]$ are distinct: the largest differing vector of norm $v$ contributes at least $v/2$ in absolute value along the axis, and all smaller contributions total at most $\sqrt a\,v/(a-1)<v/2$. The corresponding words have length at most $DD_1\sqrt a<R$, so by the local condition their products give $(\lfloor\sqrt a\rfloor+1)^{D_1}>n^2$ elements of $A^k$, a contradiction. Thus an integer $q_1=O_{D,q,\eta}(1)$ bounds the number of families.

For each nonempty family $U$, let $t_U=\log(n/|U|)/\log Q$. Choose $0\le j\le q_1$ such that $[7j+1,7j+7]$ contains none of the $t_U$. Delete the families with $t_U>7j+7$ and let $N_*$ be the minimum size of a retained family. A positive-scale family of size at least $cn/q_1$ is retained, and $N_*\ge n/Q^{7q_1+1}\ge n^{1-10\eta}$. The deleted families contain only $O(N_*/Q^6)$ blocks. Since $n^{1-\epsilon}=o(N_*/Q^6)$, the uncovered colors also number $O(N_*/Q^6)$. Finally delete fewer than $4m$ blocks from each family to obtain the required divisibility. This leaves all but $O(N_*/Q^6+m)$ colors covered.
\end{proof}

Fix the families of Lemma~\ref{lem:scale-families}. Choose an integer $C\ge10$ with $C/2\ge D(4+q_1\lceil8/c\rceil)$, and a sufficiently large multiple $K$ of four in terms of $C$. Write $L_{\min}$ for the least positive scale, and set $h=Km$, $H=(K-1)m$, $u_0=(2C+1)m$ and $\xi=10(\Delta+1)/N_*$. For a fixed $\tau>0$, let $\vartheta$ be the constant in Proposition~\ref{prop:placement} with $\varepsilon=\tau$, parameters $D,q_1,C$ and $\ell=2C$.

We shall choose an $h$-set $J$ of first colors of blocks in one family of scale $L_{\min}$, and two disjoint $m$-sets $U_1,U_2\subseteq J$. Let $B$ be the concatenation of independent uniform ordered $m/2$-samples of $U_1,U_2$. Write $J_B=J\setminus c(W(B))$ (so $|J_B|=H$). Conditional on $B$, choose a uniformly random ordering of $J_B$, independently of all other choices, and let $\sigma_j$ be the product of its last $j$ colors. Denote probabilities and expectations under this sampling by $\Pr_0$ and $\mathbb E_0$.

\begin{lemma}\label{lem:scale-reserve}
The sets $J,U_1,U_2$ can be chosen so that $\max_{g\in G}\Pr_0(\sigma(B)=g)\le200\xi$, $\Pr_0(B\text{ is not a path ordering})\le\vartheta$, and
\begin{align}
 \mathbb E_0\sum_{j=1}^{H-1}M_{u_0}(\lambda_{j,J_B})&\le1/16,\label{eq:terminal-concentration}\\
 \Pr\nolimits_0(\text{the ordering of }J_B\text{ is not a path ordering})&\le1/32.\label{eq:unused-colors}
\end{align}
Moreover, for any two words $w,w'$ of length $j$ on $J$, both $z(w)^{-1}z(w')$ and $z(w)z(w')^{-1}$ are translations of norm $O(jaL_{\min})$.
\end{lemma}

\begin{proof}
Choose $J$ uniformly from the available first colors and $U_1,U_2$ uniformly subject to disjointness. There are at least $N_*-4m$ available colors. By Lemma~\ref{lem:ordered-color-exposure}(iii), a uniform $t$-set $U$ of them satisfies $\mathbb E\|\lambda_{j,U}\|_2^2\le\binom tj^{-1}+2/N_*$ for $1\le j<t\le h$. In particular, $\mathbb E\|\lambda_{m/2,U_i}\|_2^2\le3\xi$ for $i=1,2$. Also $J_B$ is a uniform $H$-set. Thus by Cauchy--Schwarz inequality,
\[
 \mathbb E\sum_{j=1}^{H-1}M_{u_0}(\lambda_{j,J_B})
 \le\sum_{j=1}^{H-1}\sqrt{u_0/\binom Hj}+H\sqrt{2u_0/N_*}<1/100
\]
for sufficiently large $K$ and then $n$, using $\sum_{j=1}^{H-1}\binom Hj^{-1/2}=O(H^{-1/2})$. By exposing all but one color in each interval, the probability that either $B$ or the ordering of $J_B$ is not a path ordering is $O(h^2/N_*)=o(1)$. By Markov's inequality, with probability at least $1-6/200-16/100-o(1)>0$, the sets $J,U_1,U_2$ satisfy \eqref{eq:terminal-concentration}, \eqref{eq:unused-colors}, $\Pr_0(B\text{ is not a path ordering})\le\vartheta$ and $\|\lambda_{m/2,U_i}\|_2^2\le200\xi$ for $i=1,2$. Fix such sets. By Cauchy--Schwarz inequality, we have $\Pr_0(\sigma(B)=g)\le200\xi$.

By the type condition, all colors of $J$ have a common linear part $Q'$ and translation vectors within $O(aL_{\min})$ of a common vector $c'$. The model of a word of length $j$ on $J$ has linear part $(Q')^j$ and translation vector within $O(jaL_{\min})$ of $\sum_{r=0}^{j-1}(Q')^rc'$. The assertion about relative isometries follows.
\end{proof}

Remove the $h$ blocks represented by $J$ and call their other colors, together with the colors not covered by the families, exceptional.

\begin{lemma}\label{lem:exceptional-path}
There is a rainbow path $P$ from $1$ using all exceptional colors, no color of $J$, and otherwise whole blocks from the remaining families. It satisfies $|V(P)|=O(N_*/Q^6+m)$ and
\begin{equation}\label{eq:initial-path}
 \Pr\nolimits_0(\sigma_j^{-1}\in V(P)\setminus\{1\}\text{ for some }1\le j<H)\le1/100.
\end{equation}
After removing the blocks used by $P$, all families have size at least $N_*/2$ and retain the divisibility of Lemma~\ref{lem:scale-families}.
\end{lemma}

\begin{proof}
Choose a positive-scale family of maximum remaining size, $\Omega(n)$. Let $e_0$ be the number of exceptional colors and $L_0=(D+1)(e_0+4m+1)=O(N_*/Q^6+m)$. Define $d(g)=\sum_{j=1}^{H-1}\mathbb E_0\lambda_{j,J_B}(g^{-1})$ and $Z=\{g\ne1:d(g)>1/(100L_0)\}$. Since $\sum_gd(g)=H-1$, we have $|Z|\le100HL_0$.

Fix an ordering of the exceptional colors. From the current endpoint $v$, append an unused block $w$ from the chosen family followed by the next exceptional color $x$. Each new vertex is $v\sigma(w')$ for a nonempty prefix $w'$ of $w$, or $v\sigma(w)x$. By Proposition~\ref{prop:order-blocks}(iii), at most $O_D(\Delta)$ blocks give any prescribed new vertex. Since $x\ne1$, if $v\sigma(w)x$ coincides with a vertex of the appended block, a nonempty suffix of $w$ has product $x^{-1}$. Thus at each step earlier vertices, $Z$ and repetitions exclude only $O_D(\Delta(L_0+HL_0+1))=o(N_*)$ blocks, and only $O(L_0)$ have been used. Append fewer than $4m$ further blocks, avoiding the same forbidden vertices, to restore divisibility by $4m$.

We obtain a path of length at most $L_0$ whose noninitial vertices avoid $Z$. Hence $\sum_{g\in V(P)\setminus\{1\}}d(g)\le1/100$, proving \eqref{eq:initial-path}. All sizes are at least $N_*/2$, as only $O(L_0)$ further blocks were removed. In particular the least positive scale is still $L_{\min}$.
\end{proof}

Let $y$ be the endpoint of $P$ and $F=y^{-1}V(P)$. The remaining blocks use precisely $S\setminus(J\cup c(P))$. We partition them into an ordered list of parts $A_1,\ldots,A_u$. Each part consists of four $m$-sets from one positive-scale family and some $m$-sets from families of scale zero, with two of the four positive-scale sets distinguished. The parts of each positive-scale family occur consecutively and their scales $L_1,\ldots,L_u$ are nonincreasing. We require that each part have total length at most $Cm/2$.

In each part choose independent uniform ordered $m/2$-samples of the distinguished sets, let $B_i$ be their concatenation, and let $X_i$ be the concatenation of a uniform ordering of the remaining blocks. Set $B_{u+1}=B$, $X_0=\emptyset$ and $C_i=B_iX_{i-1}$. All choices for different parts and for $B$ are independent under $\Pr_0$. Each $|C_i|$ is fixed and lies in $[m,Cm]$. Let $E_i$ be the event that a nonempty closed subwalk of $W(C_1\cdots C_{u+1})$ of length at most $2Cm$ ends at a noninitial position of $C_i$. In $E_1$ also include a visit to $F$ at a noninitial position of $B_1$.

\begin{proposition}\label{prop:prepare-blocks}
For every fixed $\tau>0$ and sufficiently large $n$, the families, sets $J,U_1,U_2$ and path $P$ can be chosen as in Lemmas~\ref{lem:scale-families}--\ref{lem:exceptional-path}, and the remaining blocks partitioned into parts as above, so that for every $i\in[u+1]$ and $g\in G$, $\Pr_0(E_i)\le\tau$ and $\Pr_0(\sigma(B_i)=g)\le200\xi$.
\end{proposition}

\begin{proof}
Let $\theta$ be given by Proposition~\ref{prop:placement} with $\varepsilon=\tau$ and $\ell=2C$. Apply Lemmas~8.2--8.4 with this choice of $\theta$. For each positive-scale family, form parts with four positions for $m$-sets, two of which are distinguished. Distribute the positions for $m$-sets of each zero-scale family as evenly as possible among the parts. Since at least $cn/2$ positive-scale blocks remain, there are at least $cn/(8m)$ parts. By our choice of $C$, each part has total length at most $Cm/2$. Arrange the parts in the required order.
For a uniform $m$-set $U$ of a positive-scale family of size $N\ge N_*/2$, let $\nu_U$ be the product distribution of a uniform ordered $m/2$-sample of $U$. By the argument of Lemma~\ref{lem:ordered-color-exposure}(iii), using the fact that at most $\Delta$ blocks have any prescribed product, we have $\mathbb E\|\nu_U\|_2^2\le\binom{m}{m/2}^{-1}+\Delta/(N-m+1)\le3\xi$.
Every family has size at least $n^{9/10}$, and exactly half of the positions of each positive-scale family are distinguished, while none of the positions of the zero-scale families are distinguished. Moreover, $m(\Delta+1)|F|=o(N_*)$, and Lemma~8.3 gives the required bounds for $B$. Thus Proposition~\ref{prop:placement} yields the desired partition.
\end{proof}

\subsection{Intersections with previously visited vertices}

Call $C_1,C_{u+1}$ and every $C_i$ for which $A_{i-1},A_i$ use different positive-scale families \emph{boundary segments}. Together they have $O(m)$ edges. The other segments form boundedly many maximal subwalks in which the positive-scale blocks all belong to one family of scale $L$. Call each such subwalk \textit{a subwalk of scale $L$}. The position type of an internal vertex records its block type and prefix length. Positions between complete blocks (including the subwalk endpoints), called block boundaries, have one additional type, with prefix isometry $(0,I)$.

\begin{proposition}\label{prop:scale-intersections}
Let $W_L$ be a subwalk of scale $L$. Suppose that for every $g,g'\in Y\subseteq G$, some word of length at most $R$ on $S_0\cup S_0^{-1}$ has product $g^{-1}g'$ and model translation of norm at most $b'L$, for some $b'\ge0$. Then two positions of the same type in $Y$, at distance at most $\lfloor R/2\rfloor$ along $W_L$, are at distance $O(b'+a+m)$. Thus $W_L$ has at most $O((b'+a+m)(n/R+1))$ positions in $Y$ and at most $O((1+(b'+a)/m)(n/R+1))$ segment ends in $Y$, with constants independent of $b'$ and $Y$.
\end{proposition}

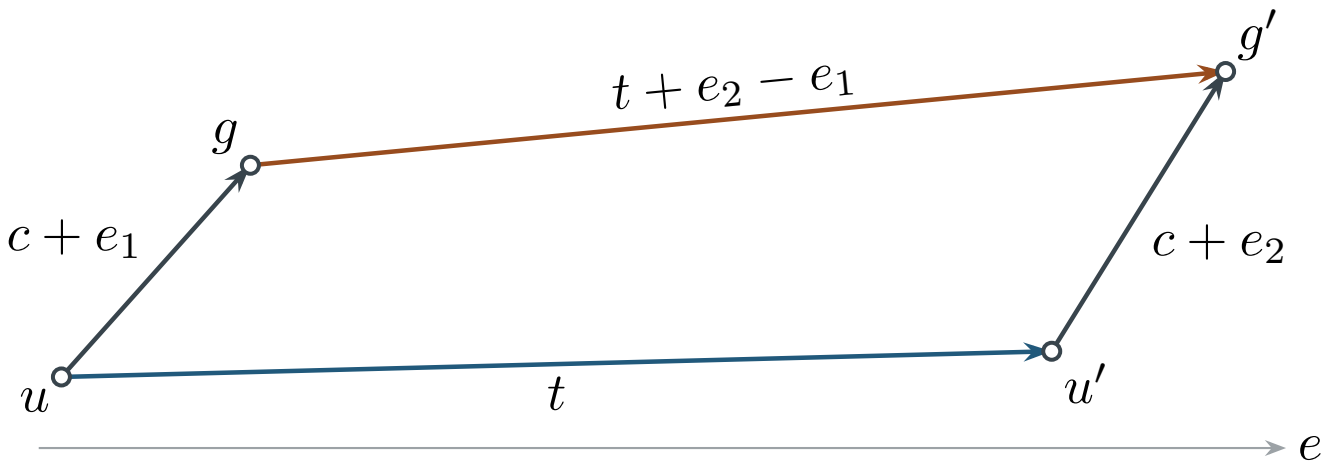
\begin{figure}[tbp]
\centering
\begin{tikzpicture}[x=1cm,y=1cm]
 \coordinate (x) at (0,0); \coordinate (y) at (6.55,.17);
 \coordinate (xp) at (1.25,1.40); \coordinate (yp) at (7.70,2.02);
 \draw[axisg] (-.15,-.47)--(8.1,-.47) node[el,right] {$e$};
 \draw[edgeA] (x)--node[el,below]{$t$}(y);
 \draw[edgeN] (x)--node[el,above left]{$c+e_1$}(xp);
 \draw[edgeN] (y)--node[el,below right]{$c+e_2$}(yp);
 \draw[edgeB] (xp)--node[el,above,sloped]{$t+e_2-e_1$}(yp);
 \foreach \v in {x,y,xp,yp}{\node[gv] at (\v) {};}
 \node[el,below left] at (x) {$u$};
 \node[el,below right] at (y) {$u'$};
 \node[el,above left] at (xp) {$g$};
 \node[el,above right] at (yp) {$g'$};
\end{tikzpicture}
\caption{Two positions of the same type, drawn in model coordinates. The block starts are $u,u'$ and the two prefix positions are $g,g'$. The common vector $c$ cancels, so the relative translation has norm $\|t+e_2-e_1\|$.}
\label{fig:drift}
\end{figure}

\begin{proof}
Let $e$ be the axis of the positive-scale family. Between two block boundaries at distance $v$ along $W_L$, write $(t,I)$ for the model isometry of the connecting word. Each block has nonnegative projection on $e$, and each complete segment contributes at least $mL/2$. Since $|C_i|\le Cm$, omitting at most two incomplete segments gives $\langle t,e\rangle\ge(v/(2C)-2m)L$.

Consider two positions of the same type containing $g,g'\in Y$, at distance at most $R/2$. The model translation between the starts of their blocks is $t$. Their prefix isometries are $(c+e_1,Q'),(c+e_2,Q')$ with $\|e_1\|+\|e_2\|=O_b(aL)$; for block boundaries, take $c=e_1=e_2=0$ and $Q'=I$. The relative isometry is $(c+e_1,Q')^{-1}(t,I)(c+e_2,Q')=((Q')^{-1}(t+e_2-e_1),I)$. By the local condition, its translation has norm at most $b'L$. Thus $\|t\|=O((b'+a)L)$, giving $v=O(b'+a+m)$. Moving from block starts to the positions changes their distance by at most $2D$ (Figure~\ref{fig:drift}).

Partition $W_L$ into $O(n/R+1)$ subwalks of length at most $\lfloor R/2\rfloor$ and sum over the boundedly many position types. This proves the first count. The second follows because all segment ends have the same type and consecutive ends are at distance at least $m$.
\end{proof}

\FloatBarrier

\subsection{Completing the ordering}

Let $W=2C+5$ and fix $\tau<(100W)^{-W-1}$. Fix a partition and path $P$ given by Proposition~\ref{prop:prepare-blocks}, and write $Y_i=(B_i,X_i)$ for $i\in[u]$ and $Y_{u+1}=B$. Since $|C_i|\ge m$, each $E_i$ depends only on choices indexed by $[\max(1,i-W+1),i]$. Let $T_i$ denote the support of $\sigma(B_i)$ under $\Pr_0$, set $L_{u+1}=L_{\min}$, and write $U_*=ma(n/R+1)$.

\begin{lemma}\label{lem:earlier-positions}
Fix the choices through $i-1$, and let $p$ be the end of $C_{i-1}$ (or $1$ if $i=1$). For every product $z_0$ of a word on $S_0$ of length at most $2Cm$, at most $O(U_*)$ positions before $C_i$ belong to $pT_i z_0$.
\end{lemma}

\begin{proof}
For $g=pxz_0$ and $g'=px'z_0$ in $pT_i z_0$, write $g^{-1}g'=z_0^{-1}x^{-1}x'z_0$ as a word of length $O_C(m)<R$. If $i\le u$, the model of $x^{-1}x'$ is a translation of norm $O(maL_i)$, since $B_i$ consists of $m$ blocks of scale $L_i$. For $i=u+1$, this follows from Lemma~\ref{lem:scale-reserve}. Conjugation preserves the norm of a translation. Each earlier nonboundary segment belongs to a subwalk of scale at least $L_i$, so Proposition~\ref{prop:scale-intersections} applies with $b'=O(ma)$. Summing over the boundedly many subwalks and including the $O(m)$ boundary positions gives $O(U_*)$.
\end{proof}

\begin{figure}[tbp]
\centering
\begin{tikzpicture}[x=1cm,y=1cm]
 \filldraw[fill=inkB!9,draw=inkB!70,rounded corners=7pt] (2.12,-.42) rectangle (4.85,.62);
 \node[el,text=inkB,above] at (3.48,.64) {earlier vertices in $Y$};
 \foreach \i/\x in {1/.25,2/1.18,3/2.35,4/3.18,5/4.02,6/4.71,7/5.72,8/6.62}{\node[gv] (v\i) at (\x,0) {};}
 \foreach \i/\j in {1/2,2/3,3/4,4/5,5/6,6/7,7/8}{\draw[edgeN] (v\i)--(v\j);}
 \node[el,below=2pt] at (.25,-.04) {$1$};
 \node[el,below=2pt] at (6.62,-.04) {$p$};
 \foreach \x in {2.35,3.18,4.02,4.71}{\fill[inkB] (\x,0) circle (1.8pt);}
 \draw[edgeA] (6.62,0)--(8.05,0) node[pos=.49,above,el] {$B_i$};
 \node[gv] (b) at (8.05,0) {};
 \node[el,below=2pt] at (b.south) {$px$};
 \draw[edgeG] (b) to[bend left=24] node[el,above] {$z_0$} (10.18,0);
 \node[gv] (z) at (10.18,0) {};
 \node[el,below=2pt] at (z.south) {$pxz_0$};
\end{tikzpicture}
\caption{At a fixed position after $B_i$, the new vertex has the form $pxz_0$, where $x\in T_i$ and $Y=pT_i z_0$. Only earlier vertices belonging to $Y$ can coincide with it (the highlighted vertices).}
\label{fig:possible-intersections}
\end{figure}
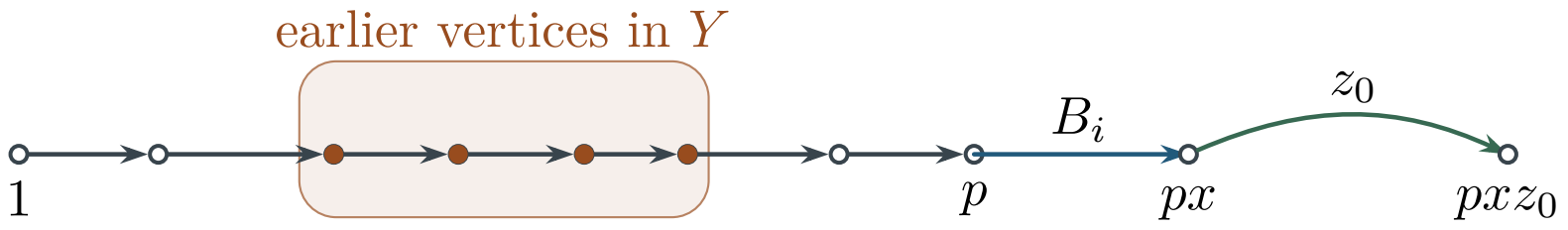

In particular, at each specified position from the end of $B_i$ through $X_{i-1}$, the possible vertices have the form $p\sigma(B_i)z_0$, where $z_0$ is the product of a fixed prefix of $X_{i-1}$ (Figure~\ref{fig:possible-intersections}). This also holds for a proper prefix of an independently fixed $B_{i+1}$, with $z_0$ including all of $X_{i-1}$.

\begin{lemma}\label{lem:extend-blocks}
There is a distribution $\Pr$ on the choices $Y_i$ such that $V=W(C_1\cdots C_{u+1})$ is a rainbow path whose noninitial vertices avoid $F$. Furthermore, for every $i$, event $Y_i\in\mathcal A$ and history of positive probability, $\Pr(Y_i\in\mathcal A\mid Y_1,\ldots,Y_{i-1})\le2\Pr_0(Y_i\in\mathcal A)$.
\end{lemma}

\begin{proof}
Choose $Y_i$ successively. After fixing $l$ choices on which $E_k$ depends, require that its conditional probability under $\Pr_0$ be at most $\tau(100W)^l$, as holds for $l=0$ by Proposition~\ref{prop:prepare-blocks}. By Markov's inequality, each step excludes probability at most $W/(100W)=1/100$. Since $\tau(100W)^W<1$, no $E_k$ occurs when all choices are fixed.

Let $L_i'$ be the event that a proper nonempty prefix of $B_i$ reaches $F$ or ends a closed subwalk of length greater than $2Cm$. Before step $i$ we require $\Pr_0(L_i'\mid Y_1,\ldots,Y_{i-1})\le1/5$, which holds for $i=1$ by the bound on $E_1$. Exclude $L_i'$. At every other noninitial position of $C_i$, the vertex is $p\sigma(B_i)z_0$ as above. Any intersection at distance greater than $2Cm$ occurs with a position before $C_i$. By Lemma~\ref{lem:earlier-positions}, \eqref{eq:translate-count} and $\max_g\Pr_0(\sigma(B_i)=g)\le200\xi$, the probability of such an intersection or a visit to $F$ is $O(m\xi(U_*+|F|))=o(1)$. Indeed, $m\xi |F|=O(m(\Delta+1)(Q^{-6}+m/N_*))=o(1)$ and $m\xi U_*=O(Q^3(n^{11\eta}/R+n^{-1+11\eta}))=o(1)$.

For $i\le u$, fix independently $B_{i+1}$. As $|C_i|+|B_{i+1}|\le2Cm$, a closed subwalk witnessing $L_{i+1}'$ starts before $C_i$. The same estimate for the prefix positions of $B_{i+1}$, including visits to $F$, gives $\Pr_0(L_{i+1}'\mid Y_1,\ldots,Y_{i-1})=o(1)$ after averaging. By Markov's inequality, the requirement at step $i+1$ fails with probability $o(1)$ at step $i$.

The total probability excluded at each step is at most $1/100+1/5+o(1)<1/2$. Sampling at each step under $\Pr_0$ conditional on the remaining outcomes gives the asserted distribution $\Pr$. No nonempty closed subwalk or noninitial visit to $F$ remains.
\end{proof}

\begin{figure}[!htbp]
\centering
\begin{tikzpicture}[x=1cm,y=1cm]
 \coordinate (o) at (0,0); \coordinate (a) at (1.0,0); \coordinate (s) at (2.55,0);
 \coordinate (v) at (4.85,0); \coordinate (y) at (7.25,0); \coordinate (t) at (9.65,0); \coordinate (end) at (11.6,0);
 \draw[edgeN] (o)--(a);
 \draw[edgeN] (a)--(s);
 \draw[edgeN] (s)--node[el,below] {$\sigma_j$}(v);
 \draw[edgeA] (v)--node[el,above] {$P$}(y);
 \draw[edgeG] (y)--node[el,above] {prefix of $V$}(t);
 \draw[edgeG] (t)--(end);
 \foreach \v in {o,a,s,v,y,t,end}{\node[gv] at (\v) {};}
 \node[el,below=4pt] at (o) {$1$};
 \node[el,below=4pt] at (s) {$x\sigma_j^{-1}$};
 \node[el,below=4pt] at (v) {$x$};
 \node[el,below=4pt] at (y) {$xy$};
 \node[el,below=4pt] at (t) {$xyp_t$};
 \draw[rangeN] (.03,.17)--(.03,.34)--(4.8,.34)--(4.8,.17);
 \node[el,above] at (1.23,.37) {ordering of $J_B$};
 \draw[inkB,dashed,line width=.8pt] (s) .. controls (4.1,2.02) and (8.1,2.02) .. node[el,above,text=inkB] {$\sigma_j^{-1}=yp_t$} (t);
\end{tikzpicture}
\caption{The final ordering, where $x$ is the product of the initial ordering of $J_B$.}
\label{fig:final-join}
\end{figure}
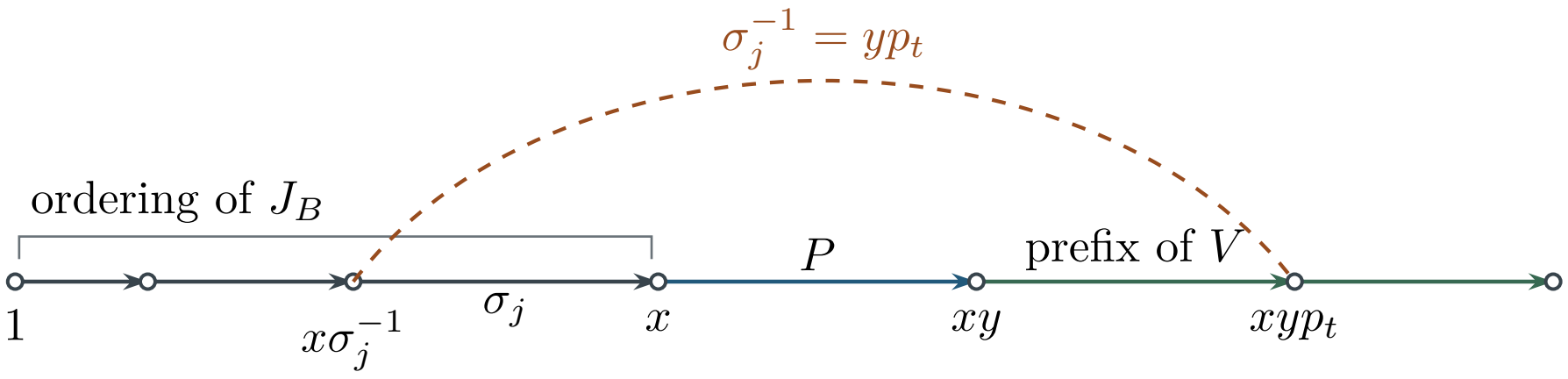

It remains to order the unused colors $J_B$ and place them before the concatenation of $P$ and $yV$. Figure~\ref{fig:final-join} illustrates the possible intersections. The next lemma bounds the number of intersections with the interior segments of $V$.

\begin{lemma}\label{lem:interior-weight}
Fix a possible value of $B$ under $\Pr_0$ and $1\le j<H$, and let $w_j(v)=\lambda_{j,J_B}((yv)^{-1})$. Sample $Y_1,\ldots,Y_u$ according to their marginal distribution under $\Pr$ from Lemma~\ref{lem:extend-blocks}. The expected sum of $w_j(v)$ over the noninitial positions of $C_2,\ldots,C_u$ is $O(\xi U_*)$, uniformly in $B$.
\end{lemma}

\begin{proof}
For a specified position of $C_s$, condition on the choices through $s-2$ and let $p$ be the end of $C_{s-2}$ (or $1$ if $s=2$). At a proper prefix of $B_s$, replace choices $s-1,s$ by their independent distributions under $\Pr_0$, at a cost of four by Lemma~\ref{lem:extend-blocks}. Fixing $Y_s$, the vertex has the form $p\sigma(B_{s-1})\sigma(X_{s-2})z_0$ with $z_0$ fixed. At other positions, condition also on $Y_{s-1}$, so the vertex is a fixed left and right translate of $\sigma(B_s)$. Since $\sum_v w_j(v)=1$ and the product probabilities under $\Pr_0$ are at most $200\xi$, the conditional expected weight at each position is at most $800\xi$. The $O(m)$ positions with $s=2$ or for which $C_{s-2},C_{s-1},C_s$ do not lie in a single subwalk of one scale contribute $O(m\xi)$.

Fix a subwalk $W_L$ and a position type $\gamma$. Let $\mathcal V_\gamma$ consist of products of words of length at most $2Cm$ formed from complete blocks belonging to parts with $B_i$ or $X_i$ in $W_L$, followed by a prefix of type $\gamma$ (empty at a block boundary). These blocks have scale $L$ or zero, so each such word has model isometry $(c+e_0,Q')$ for fixed $c,Q'$ depending on $\gamma$, where $\|e_0\|=O(maL)$. Let $\mathcal D_j$ consist of inverses of products of ordered $j$-samples of $J_B$. When $C_{s-2},C_{s-1},C_s$ lie in $W_L$, the word from $p$ to a position of type $\gamma$ in $C_s$ has product in $\mathcal V_\gamma$. Consequently, that position has positive weight only if $p\in Y_\gamma:=y^{-1}\mathcal D_j\mathcal V_\gamma^{-1}$. As the partition and $B$ are fixed, this condition on $p$ is determined before choices $s-1,s$, so the conditional expectation bound at any position in $C_s$ can be multiplied by $\sum_\gamma\mathbf1_{\{p\in Y_\gamma\}}$.

For $g=y^{-1}dv^{-1}$ and $g'=y^{-1}d'(v')^{-1}$ in $Y_\gamma$, the quotient $g^{-1}g'=vd^{-1}d'(v')^{-1}$ has a representation of length $O(Cm+H)<R$. By Lemma~\ref{lem:scale-reserve}, the model of $d^{-1}d'$ is a translation $(t,I)$ of norm $O(HaL_{\min})$. Write the models of $v,v'$ as $(c+e_1,Q'),(c+e_2,Q')$. Then the model of $g^{-1}g'$ is the translation by $e_1-e_2+Q't$, of norm $O(maL)$, since $L\ge L_{\min}$ and $H=O(m)$. By Proposition~\ref{prop:scale-intersections}, there are $O(a(n/R+1))$ segment ends of $W_L$ in $Y_\gamma$, each accounting for at most $Cm$ positions. Summing over the boundedly many subwalks and position types gives $O(U_*)$ such positions with multiplicity in every outcome. The conditional expectation bound now gives $O(\xi U_*)$.
\end{proof}

\begin{proof}[Proof of Proposition~8.1]
Choose the words according to $\Pr$ as in Lemma~8.8, so that $P$ and $yV$ meet only at $y$. Conditional on $B$, choose a uniformly random ordering of $J_B$ independently of all other choices, and follow it by the color sequences of $P$ and $yV$. All colors of $S$ occur exactly once.

By Lemma~8.8, the marginal distribution of $B$ under $\Pr$ is bounded by twice its distribution under $\Pr_0$. Hence, by \eqref{eq:unused-colors} and \eqref{eq:initial-path}, the probability that the initial ordering is not a path ordering or that a noninitial vertex of its walk coincides with a noninitial vertex of the subsequent translate of $P$ is at most $1/16+1/50$. For a noninitial vertex $v$ of $V$, such an intersection with its translated copy requires $\sigma_j^{-1}=yv$ for some $1\le j<H$. Since $C_1$ and $C_{u+1}$ have at most $2Cm$ noninitial vertices in total, the probability of such an intersection with either segment is at most $2\mathbb E_0\sum_{j=1}^{H-1}M_{u_0}(\lambda_{j,J_B})\le1/8$ by \eqref{eq:terminal-concentration}.

For the remaining positions, Lemma~8.8 allows us to sample $B$ independently under $\Pr_0$ while keeping the distribution of the preceding choices unchanged, at the expense of a factor of two in the probability bound. Conditional on $B$, Lemma~8.9 bounds the expected total weight of these positions by $O(\xi U_*)$ for each $1\le j<H$. Summing over $j$, the probability of any further intersection is $O(H\xi U_*)=o(1)$. Thus the probability that two nonempty partial products coincide is at most $1/16+1/50+1/8+o(1)<1$, as required.
\end{proof}

\FloatBarrier

\section{Rainbow paths in left cosets}\label{sec:dense-subgroup}

Recall that for every subgroup $K\le G$, left translation identifies the Cayley digraph on $K$ with its copy on each left coset.

We first record the multiplicative version of the small-cut argument of Kuang and Wang~\cite[Lemmas~8.2 and~8.3]{KuangWang}.

\begin{lemma}\label{lem:subgroup-cut-descent}
Let $A\subseteq Q\setminus\{1\}$ have density $\sigma>0$ in a finite group $Q$, and let $0<\varepsilon\le1/2$. There is a subgroup $K\le Q$ containing at least $(1-\varepsilon)|A|$ elements of $A$ such that every directed cut $(X,K\setminus X)$ of $\operatorname{Cay}(K,A\cap K)$ has at least $\zeta|X||K\setminus X|$ edges, where $\zeta=\varepsilon\sigma^2/128$.
\end{lemma}

\begin{proof}
Write $h=|Q|$, $u=|A|$ and start with $H=Q$. Suppose that $M=|H|$, $d=|A\cap H|\ge u/2$ and the cut bound fails. By regularity, there is a set $X\subseteq H$ with $0<|X|\le M/2$ and fewer than $\zeta |X|(M-|X|)$ edges leaving $X$. Define $\delta(g)=|X\triangle Xg|$ for $g\in H$ and $C=\{a\in A\cap H:\delta(a)\le |X|d/(12M)\}$. Since $\sum_{a\in A\cap H}\delta(a)<2\zeta M|X|$, we have $|(A\cap H)\setminus C|<24\zeta M^2/d\le3d/8$.

If $C$ generated $H$, the undirected Cayley graph with generators $C\cup C^{-1}$ would have diameter less than $3M/(|C|+1)<6M/d$, since the closed neighborhoods of every third vertex of a shortest path are disjoint. As $\delta(g_1g_2)\le\delta(g_1)+\delta(g_2)$ and $\delta(g^{-1})=\delta(g)$, this gives $\delta(g)<|X|/2$ for all $g\in H$. However, $\sum_{g\in H}|X\cap Xg|=|X|^2$, so $M^{-1}\sum_{g\in H}\delta(g)=2|X|(1-|X|/M)\ge|X|$. Thus we may pass to the proper subgroup $\langle C\rangle$, losing at most $48\zeta M^2/u$ colors. The subgroup orders decrease by a factor of at least two, and the total loss is at most $64\zeta h^2/u=\varepsilon u/2$. In particular $d\ge u/2$ throughout, and some subgroup satisfies the required cut bound.
\end{proof}

The next lemma uses prescribed colors outside $K$ and controls the coset of the terminal vertex.

\begin{lemma}\label{lem:exterior-colors}
Let $K\le G$, let $B\subseteq K\setminus\{1\}$ have size $b\to\infty$, and let $j_1,\ldots,j_m$ be distinct elements of $G\setminus K$, where $m=o(b)$. Give the vertices independent random labels with a common distribution, one label $A$ having fixed probability $p>0$. For each left coset $W$ of $K$, let $\mathcal E_W$ be an event determined by the labels on $W$, with $\Pr(\mathcal E_W^c)=O(1/|K|)$ uniformly in $W$. Fix $y\in G$ and a set $Z$ of $O(1)$ vertices. With probability $1-o(1)$ there is a rainbow path $P$ from $y$ whose colors in order are $b_1,j_1,\ldots,b_m,j_m$ for distinct $b_i\in B$. All vertices after $y$ have label $A$ and avoid $Z$. If $v$ is the last vertex, then $\mathcal E_{vK}$ holds.
\end{lemma}

\begin{proof}
Let $T=Z\cup\{y\}$. At the current vertex $z$, choose an unused color $b'\in B$ such that $zb',zb'j_i\notin T$. Determine the labels of these two vertices and add both to $T$. If both have label $A$, extend the path by the colors $b',j_i$; otherwise repeat the procedure. Stop when the path is complete or after $M=\lceil\sqrt{b(m+\log(2b))}\rceil$ trials. Since each vertex of $T$ rules out at most two choices of $b'$, the number of excluded colors is at most $m+2(|Z|+1+2M)=o(b)$. Moreover, as $j_i\notin K$, the two vertices are distinct, and their labels are independent of all labels determined in previous trials. Thus each trial succeeds with conditional probability $p^2$. Since $m=o(M)$, the probability that the path is not completed within $M$ trials is $o(1)$.
To bound the probability that $\mathcal E_W$ fails, we may sample all labels in a left coset $W$ when $W$ first meets $T$, without changing the procedure above. At that time, the labels in $W$ are independent of those in the previously sampled cosets. Since $T$ meets at most $|Z|+1+2M=o(|K|)$ left cosets, the probability that $\mathcal E_W$ fails for any such coset is $o(1)$. In particular, $\mathcal E_{vK}$ holds with probability $1-o(1)$, including when $m=0$.
\end{proof}

Let $n\to\infty$, and set $\xi=10^{-7}$, $\alpha=1/50000$, $k=\lfloor n^{1-\alpha}\rfloor$, $\mu=n^{-2\alpha}$, $p=1/32$, $q=29/32$ and $\ell=\lfloor kp^3/1000\rfloor$. For a family $\mathcal D$ of ordered pairs of colors, let $c(\mathcal D)$ denote the set of their entries.

\begin{lemma}\label{lem:pair-paths}
Let $K\le G$ have order $N\le n^{1+\xi}$, $F\subseteq K\setminus\{1\}$ with $|F|\ge n/8$, and $U$ be a left coset of $K$. Fix $e\in U$. There is a family $\mathcal P_0$ of $k+\ell$ ordered pairs in $F$ with distinct entries and a common nonidentity product such that the following holds. If $V_R$ is a $p$-random subset of $U$, then with probability $1-o(1)$ there are $w\in V_R$ and $F_e\subseteq F$ containing $c(\mathcal P_0)$ such that every $\ell$-element $\mathcal D\subseteq\mathcal P_0$ gives a rainbow $e$--$w$ path with colors $F_e\setminus c(\mathcal D)$ and all vertices after $e$ in $V_R$.
\end{lemma}

\begin{proof}
Among at least $|F|(|F|-2)$ ordered pairs $(a,b)$ of distinct colors with $ab\ne1$, some product $g$ occurs $\Omega(n^2/N)$ times. Each such pair shares an entry with at most two others. As $n^2/(Nk)\to\infty$, select a family $\mathcal P$ of $3k+\ell$ color-disjoint pairs of product $g$. By \cite[Corollary~9.5]{BBKMM} (cf.~\cite[Lemma~8.4]{KuangWang}), there are $\mathcal P_0\subseteq\mathcal P$ of size $k+\ell$ and $3k$ subfamilies of $\mathcal P$, each of size at most $40$, such that $\mathcal P\setminus\mathcal D$ is a system of distinct representatives whenever $\mathcal D\subseteq\mathcal P_0$ has size $\ell$.

Apply \cite[Lemma~9.8]{BBKMM} in the coset $U$ (identified with $K$ by left translation), using $|F|p^{42}/2^{18}\ge\max\{3k,\log N\}$. That lemma joins the two-edge paths $z_i,z_i a,z_i g$ for pairs $(a,b)$ in the $i$th subfamily using distinct colors from $F\setminus c(\mathcal P)$. All choices of representatives yield rainbow paths from $e$ to a common endpoint $w\in V_R$, otherwise in $V_R$. The joining colors together with $c(\mathcal P)$ form $F_e$. See Figure~\ref{fig:pairs}, left, for the construction; cf.~\cite[Lemma~8.5]{KuangWang}.
\end{proof}

\begin{lemma}\label{lem:terminal-coset}
Let $K\le G$ have order $N\le n^{1+\xi}$ and let $A_0\subseteq K\setminus\{1\}$ contain the colors of a family $\mathcal P_0$ of $k+\ell$ ordered pairs with all entries distinct. Let $W$ be a left coset of $K$ and $V_T$ a $p$-random subset of $W$. Denote by $\mathcal E_W$ the following event: for every $v\in W$ and $L\subseteq A_0\setminus c(\mathcal P_0)$ with $|L|\le\ell$, there is an $\ell$-element $\mathcal D\subseteq\mathcal P_0$ and a rainbow path from $v$, otherwise in $V_T$, using exactly $(L\cup c(\mathcal D))\setminus\{d\}$ for some $d\in L\cup c(\mathcal D)$. Then $\Pr(\mathcal E_W^c)=o(1/N)$.
\end{lemma}

\begin{proof}
We use the argument of \cite[Lemma~8.6]{KuangWang} (see also \cite[Lemma~9.9]{BBKMM}). Write the pairs of $\mathcal P_0$ as $(a_i,b_i)$. Fix $x\in W$ and distinct $a,b\in A_0$ with $ab\ne1$. The steps $a_i,a,b$ give a rainbow path from $x$ if $a_i\notin\{1,a,b,a^{-1},(ab)^{-1}\}$, excluding at most five indices. Two candidates can meet outside $x$ only if $a_i h=a_j h'$ for some $h,h'\in\{1,a,ab\}$. Thus each candidate excludes at most nine others, so at least $(k-5)/10$ candidates can be chosen disjoint outside $x$. By Chernoff's inequality and the union bound over $x,a,b$, with failure probability at most $N^3\exp(-\Omega(kp^3))=o(1/N)$, there are at least $5\ell+10$ such candidates with all three new vertices in $V_T$, for every $x,a,b$.

Start with unused colors $L$. For two distinct unused colors $a,b$ with $ab\ne1$, extend by $a_i,a,b$ for a fresh pair, replacing $a,b$ in the unused set by $b_i$. A two-edge extension $a_i,a$ replaces $a$ by $b_i$; obtain it by truncating a candidate with auxiliary $b\notin\{a,a^{-1}\}$. The only obstruction to a three-edge extension when at least two colors remain is an inverse pair. In that case, first use a two-edge extension and then a three-edge extension (Figure~\ref{fig:pairs}, right). Thus at most $|L|$ fresh pairs suffice to leave a singleton if $L\ne\varnothing$. If $L=\varnothing$, first use one edge $a_i$, leaving $b_i$ unused. Continue by two-edge extensions until exactly $\ell$ pairs have been used. At each step at most $\ell$ previous indices and $3\ell$ earlier vertices exclude candidates, because their new vertex sets are disjoint. This proves $\mathcal E_W$.
\end{proof}

\begin{proposition}\label{prop:dense-subgroup}
Suppose that $S\subseteq G\setminus\{1\}$ ranges over sets in finite groups with $n=|S|\to\infty$. If there are subgroups $Q\le G$ with $|Q|\le n^{1+\xi}$ and $|S\setminus Q|=o(n)$, then $S$ has a valid ordering for all sufficiently large $n$.
\end{proposition}

\begin{proof}
We adapt the proof of Kuang and Wang~\cite[Section~8]{KuangWang}. Let $A=S\cap Q$, $\sigma=|A|/|Q|$ and $\varepsilon=(\log(2n))^{-2}$. By Lemma~\ref{lem:subgroup-cut-descent}, choose $K\le Q$ such that $A_0=S\cap K$ has size at least $(1-\varepsilon)|A|$ and its Cayley digraph on $K$ satisfies the cut bound with $\zeta=\varepsilon\sigma^2/128$. Set $N=|K|$, $J=S\setminus K$, so $|J|=o(n)$ and $(1-o(1))n\le N\le n^{1+\xi}$. If $J=\varnothing$ and $|A_0|>3N/4$, \cite[Theorem~9.10]{BBKMM} (cf.~\cite[Theorem~8.7]{KuangWang}) gives a rainbow path of length $n-1$, and $S$ is rearrangeable by Section~\ref{sec:prelim}. We may therefore exclude this case.

Choose $e\in J$ if $J\ne\varnothing$, and let $e=1$ otherwise. Set $U=eK$ and fix $y\in U\setminus\{e\}$.
Assign the colors in $A_0$ independently to $F$, to $B$, or to neither with probabilities $1/4,1/4,1/2$, respectively. If $|A_0|\le3N/4$, take $A_1=A_0$ and $A'_2=\varnothing$. Otherwise split the remaining colors uniformly and independently into $A'_1,A'_2$, and take $A_i=A'_i\cup F\cup B$ for $i=1,2$. Thus $A_0=A_1\mathbin{\dot\cup}A'_2$. By Chernoff's inequality, with probability $1-\exp(-\Omega(n))$, $|F|,|B|\ge n/8$ and, when $A_2$ is defined, $17N/32\le|A_i|\le25N/32$ for $i=1,2$. Independently partition $G$ into $V_A,V_R,V_M,V_T$ by assigning vertices independently with probabilities $p,p,q,p$.
Apply \cite[Lemma~5.7]{BBKMM} (cf.~\cite[Lemma~8.8]{KuangWang}) to $A_1$ on $U$ and, when defined, $A_2$ on $K$. Conditional on $A_i$, each color of $A_i$ belongs to $F\cup B$ independently with probability $1/2$ in the first case and $2/3$ in the second. In the latter case, for $|X|\le N/2$, at least $|X|(|A_i|-|X|)\ge N|X|/32$ edges leave $X$, so by regularity the cut bound holds with parameter $1/32$. Use cut parameter $\min\{\zeta,1/32\}$, density lower bound $\sigma/4$ and no forbidden vertices. These parameters, $\mu$ and $q$ are at least $8N^{-1/9500}$ for large $n$, since $\sigma\ge(1-o(1))n^{-\xi}$; also $q\ge(1+\mu)|A_i|/N$ and $2/3\le1-\mu q/4$.

With probability $1-o(1)$ (failure probability at most $7/N$ per application conditional on $A_i$ satisfying the size bounds), for every $D\subseteq F\cup B$ and every ordered pair of distinct endpoints in the indicated coset, there is a rainbow path between the endpoints with interior in $V_M$ using all but at most $\mu qN$ colors of $A_i\setminus D$ and no others.

For each color partition satisfying the size bounds, choose $\mathcal P_0$ as in Lemma~\ref{lem:pair-paths}. With probability $1-o(1)$, there are $w\in U\cap V_R$ and $F_e\subseteq F$ as in that lemma. For every left coset $W$, let $\mathcal E_W$ be the event in Lemma~\ref{lem:terminal-coset}, with $V_T\cap W$ as its random set. Thus $\Pr(\mathcal E_W^c)=o(1/N)$, uniformly in $W$.

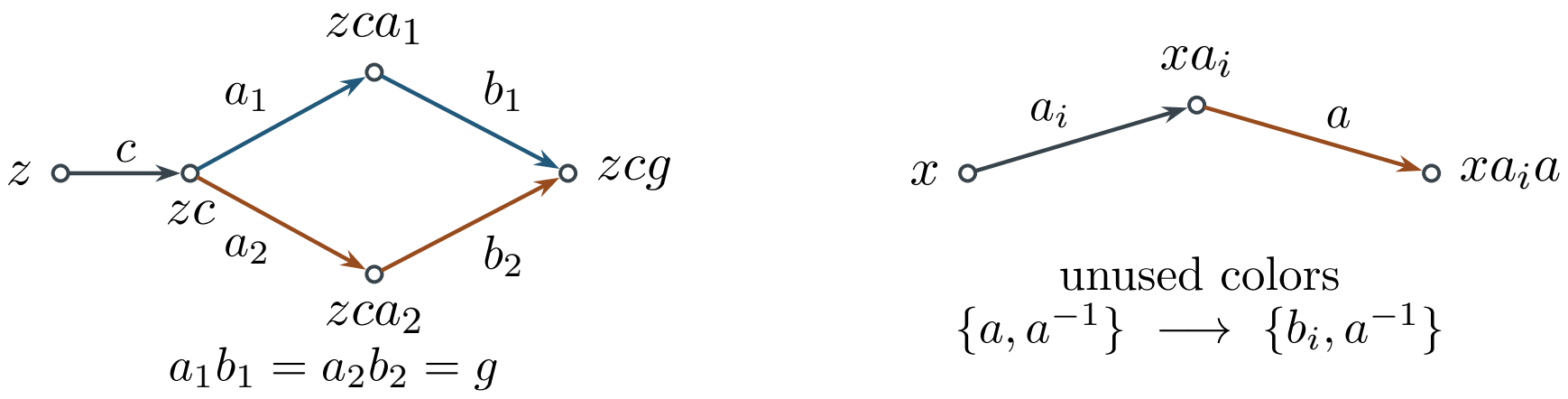
\begin{figure}[tbp]
\centering
\begin{tikzpicture}[x=1cm,y=1cm]
 \begin{scope}
  \node[gv,label=left:$z$] (s) at (0,0) {};
  \node[gv,label=below:{$zc$}] (r) at (.95,0) {};
  \node[gv,label=above:{$zca_1$}] (p) at (2.30,.74) {};
  \node[gv,label=below:{$zca_2$}] (q) at (2.30,-.74) {};
  \node[gv,label=right:{$zcg$}] (e) at (3.72,0) {};
  \draw[edgeN] (s)--node[el,above]{$c$}(r);
  \draw[edgeA] (r)--node[el,above left]{$a_1$}(p);
  \draw[edgeA] (p)--node[el,above right]{$b_1$}(e);
  \draw[edgeB] (r)--node[el,below left]{$a_2$}(q);
  \draw[edgeB] (q)--node[el,below right]{$b_2$}(e);
  \node[figtext] at (2,-1.43) {$a_1 b_1=a_2 b_2=g$};
 \end{scope}
 \begin{scope}[shift={(6.65cm,0)}]
  \node[gv,label=left:$x$] (s) at (0,0) {};
  \node[gv,label=above:{$xa_i$}] (r) at (1.68,.50) {};
  \node[gv,label=right:{$xa_i a$}] (e) at (3.40,0) {};
  \draw[edgeN] (s)--node[el,above left]{$a_i$}(r);
  \draw[edgeB] (r)--node[el,above right]{$a$}(e);
  \node[figtext,align=center] at (1.70,-.97) {unused colors\\[-1pt]
        $\{a,a^{-1}\}\ \longrightarrow\ \{b_i,a^{-1}\}$};
 \end{scope}
\end{tikzpicture}
\caption{Two uses of ordered pairs of colors. On the left, either two-edge path after $zc$ ends at $zcg$. On the right, the first color of a fresh pair $(a_i,b_i)$ breaks an inverse pair of unused colors. The two remaining colors now have nonidentity product.}
\label{fig:pairs}
\end{figure}

\begin{figure}[tbp]
\centering
\begin{tikzpicture}[x=1cm,y=1cm]
  \filldraw[cosetbox] (-.07,-.67) rectangle (2.75,1.08);
  \filldraw[cosetbox,fill=inkA!4,draw=inkA!55] (3.66,-.67) rectangle (9.24,1.08);
  \node[el,anchor=north west] at (.07,1.04) {$K$};
  \node[el,anchor=north west] at (3.79,1.04) {$eK$};
  \node[gv,label=below:$z$] (z) at (.43,.07) {};
  \node[gv,label=below:$1$] (one) at (2.15,.07) {};
  \node[gv,label=below:$e$] (e) at (4.21,.07) {};
  \node[gv,label=below:$w$] (w) at (6.45,.07) {};
  \node[gv,label=below:$y$] (y) at (8.60,.07) {};
  \draw[edgeA] (z)--node[el,above]{$P_1$}(one);
  \draw[edgeB] (one)--node[el,above]{$e$}(e);
  \draw[edgeG] (e)--node[el,above]{$P_R$}(w);
  \draw[edgeA] (w)--node[el,above]{$P_2$}(y);
  \node[gv,label=below:$v$] (v) at (5.22,-1.60) {};
  \node[gv] (term) at (2.60,-1.60) {};
  \draw[edgeB] (y) .. controls (8.57,-1.38) and (7.32,-1.60) ..node[el,above left,pos=.71]{$P_A$}(v);
  \draw[edgeG] (v)--node[el,above]{$P_T$}(term);
  \node[el,below] at (3.62,-1.62) {in $vK$};
\end{tikzpicture}
\caption{Joining the paths when $e\in S\setminus K$ and $P_1$ has positive length. The two long paths $P_1,P_2$ lie in the disjoint left cosets $K,eK$. The path $P_A$ uses the other exceptional colors. Its endpoint $v$ determines the coset of the terminal path $P_T$. This coset may coincide with $K$ or $eK$. Only the locations of the two long paths and the terminal path are specified.}
\label{fig:cosets}
\end{figure}
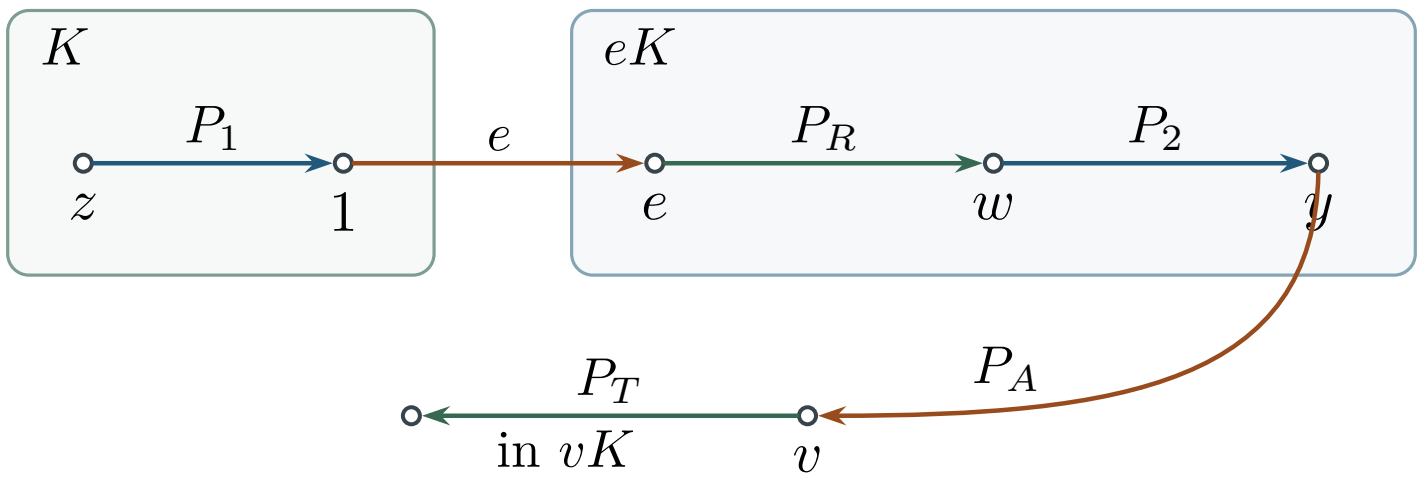

Require $e\in V_A$ and $y\in V_M$ and, if $J\ne\varnothing$, also $1\in V_M$. When $A_2$ is defined, fix $z\in K\setminus\{1\}$ and require $z\in V_M$. These requirements have probability bounded below by a positive constant. Apply Lemma~\ref{lem:exterior-colors} with initial vertex $y$, the colors of $J\setminus\{e\}$, and $Z=\{1,e,y\}$ together with $z$ if specified. With probability $1-o(1)$, we obtain a path $P_A$ ending at some $v$ such that $\mathcal E_{vK}$ holds. Let $B_A=c(P_A)\cap B$. Since all failure probabilities are $o(1)$ before imposing the required labels, we can fix an outcome with all these properties.

If $A_2$ is defined, take a rainbow $z$--$1$ path $P_1$ in $K$ with interior in $V_M$ and $c(P_1)\subseteq A'_2$ such that $|A'_2\setminus c(P_1)|\le\mu qN$. Otherwise, let $P_1$ consist only of the vertex $1$.
Similarly, take a rainbow $w$--$y$ path $P_2$ in $U$ with interior in $V_M$ and $c(P_2)\subseteq A_1\setminus(F_e\cup B_A)$ such that $|A_1\setminus(F_e\cup B_A\cup c(P_2))|\le\mu qN$. The endpoints of $P_2$ are distinct by their labels.
Let $L=A_0\setminus(F_e\cup B_A\cup c(P_1)\cup c(P_2))$. Since $A_0=A_1\mathbin{\dot\cup}A'_2$, we have $|L|\le2\mu qN\le\ell$, where the last inequality follows from $N\le n^{1+\xi}$ and $\xi<\alpha$. Moreover, $L\cap c(\mathcal P_0)=\varnothing$. Since $\mathcal E_{vK}$ holds, we obtain the terminal path $P_T$, the corresponding family $\mathcal D$ and the omitted color $d$. Finally, choose the corresponding rainbow $e$--$w$ path $P_R$ with color set $F_e\setminus c(\mathcal D)$.

Concatenate $P_1$, the edge $1\to e$ if $J\ne\varnothing$, and $P_R,P_2,P_A,P_T$ (Figure~\ref{fig:cosets}). These segments use precisely $S\setminus\{d\}$, with no color repeated. If $P_1$ has positive length, its vertices in $V_M$ lie in $K$ and those of $P_2$ in the disjoint coset $U$. The noninitial vertices of $P_R,P_A,P_T$ lie in the disjoint sets $V_R,V_A,V_T$, respectively, and $P_A$ avoids $e$ after its initial vertex. Thus the concatenation is a rainbow path of length $n-1$, so $S$ is rearrangeable.
\end{proof}

\FloatBarrier

\section{Proof of Theorem~\ref{thm:main}}\label{sec:main-proof}

\begin{proof}[Proof of Theorem~\ref{thm:main}]
Suppose that the theorem is false and let $(G,S)$ range over a sequence of counterexamples with $n=|S|\to\infty$. We may assume $G=\langle S\rangle$. By Proposition~\ref{prop:quotient-dissociation}, the image of $S$ in $G/[G,G]$ has additive dimension less than $C_0(\log n)^2/\log\log n$ for an absolute constant $C_0$.

Let $\mu$ be uniform on $S$, $\eta=(\delta_1+\mu)/2$ and $\theta=\check\eta*\eta$. Take $t=\lceil n^{8\cdot10^{-8}}\rceil$ and $p_t=\theta^{*t}(1)$. Since $\log(2n)\le t\le n^{1/4}$ and $S$ is not rearrangeable, Proposition~\ref{prop:lazy} gives $p_t>c/(nt)$ for some absolute $c>0$.

Recall that $\theta\ge\mu/4$ and its convolution operator is positive semidefinite. Choose $S_0,A,k$ by Lemma~\ref{lem:large-return-ball} and $r_0,c_1,\widehat L,\pi,j,\mathcal C$ by Proposition~\ref{prop:model}. For each $s\in S_0$, set $z(s)=j(\widehat s)$, and let $R=\lfloor r_0\min\{1,c_1\}/3\rfloor$. If $w,w'$ are words of length at most $R$ on $S_0\cup S_0^{-1}$ with $\sigma(w)=\sigma(w')$, then concatenating $w$ with the reverse of $w'$ with all colors inverted gives a relation of length at most $c_1r_0$. Hence $z(w)=z(w')$ by Proposition~\ref{prop:model}(i). Also $R=\Omega(t^{5/24}/(\log(2n))^{1/4})$ and $|A^k|\le8/p_t=O(nt)$. Since $(8\cdot10^{-8})(5/24)>10^{-8}$, we have $n^{10^{-8}}\le R\le k$ and $|A^k|\le n^2$ for sufficiently large $n$.

Apply Lemma~\ref{lem:planar} and pass to the resulting subsequence. If (i) holds, let $H$ be the subgroup given there. By Proposition~\ref{prop:model}(iii), $Q=\pi(j^{-1}(H))$ is a subgroup with $|S\setminus Q|=o(n)$ and $|Q|\le96/p_t=O(nt)\le n^{1+10^{-7}}$. Proposition~\ref{prop:dense-subgroup} gives a contradiction.

In case (ii), Lemma~\ref{lem:planar} gives blocks satisfying (i)--(iii) of Proposition~\ref{prop:order-blocks}, and these use all but $O(nt^{-1/12}+\log(2n))=O(n^{1-10^{-9}})$ colors. Thus Proposition~\ref{prop:order-blocks} implies that $S$ is rearrangeable, again a contradiction.
\end{proof}

\FloatBarrier

\section*{Use of artificial intelligence}
The proof of Theorem~1.6 is due to the authors. We developed the proof of Theorem~1.4 through discussions with an AI assistant. We also used the assistant to refine the choice of parameters, polish the exposition, and prepare the figures. We take responsibility for the mathematical content of the paper and its presentation.


\begin{thebibliography}{99}

\bibitem{AlspachLiversidge}
B. Alspach and G. Liversidge, \emph{On strongly sequenceable abelian groups}, Art Discrete Appl. Math. \textbf{3} (2020), no.~1, Paper P1.02, 19 pp.

\bibitem{ArchdeaconDinitzMatternStinson}
D. S. Archdeacon, J. H. Dinitz, A. Mattern and D. R. Stinson, \emph{On partial sums in cyclic groups}, J. Combin. Math. Combin. Comput. \textbf{98} (2016), 327--342.

\bibitem{BBKMM}
B. Bedert, M. Buci\'c, N. Kravitz, R. Montgomery and A. M\"uyesser, \emph{On Graham's rearrangement conjecture over $\mathbb F_2^n$}, arXiv:2508.18254v1, 2025.

\bibitem{BedertKravitz}
B. Bedert and N. Kravitz, \emph{Graham's rearrangement conjecture beyond the rectification barrier}, Israel J. Math. \textbf{273} (2026), 471--500.

\bibitem{BucicEtAl}
M. Buci\'c, B. Frederickson, A. M\"uyesser, A. Pokrovskiy and L. Yepremyan, \emph{Towards Graham's rearrangement conjecture via rainbow paths}, Adv. Math. \textbf{492} (2026), Paper 110892.

\bibitem{BuhlerEtAlJuggling}
J. Buhler, D. Eisenbud, R. Graham and C. Wright, \emph{Juggling drops and descents}, Amer. Math. Monthly \textbf{101} (1994), no.~6, 507--519.

\bibitem{ChungGrahamJuggling}
F. Chung and R. Graham, \emph{Universal juggling cycles}, Integers \textbf{7} (2007), no.~2, A8.

\bibitem{CostaDellaFioreWeak}
S. Costa and S. Della Fiore, \emph{Weak sequenceability in cyclic groups}, J. Combin. Des. \textbf{30} (2022), no.~12, 735--751.
\bibitem{CostaDellaFioreBounds}
S. Costa and S. Della Fiore, \emph{New bounds for (weak) sequenceability in $\mathbb Z_k$}, arXiv:2602.19989, 2026.
\bibitem{CostaDellaFioreFengLiu}
S. Costa, S. Della Fiore, T. Feng and H. Liu, \emph{Kneserized anticoncentration and reverse absorption for Graham's rearrangement conjecture}, arXiv:2608.10015v2, 2026.
\bibitem{CostaDellaFioreFontanaVena}
S. Costa, S. Della Fiore, M. Fontana and L. Vena, \emph{Graham conjecture on small sets in abelian groups}, arXiv:2603.20961, 2026.
\bibitem{CostaDellaFioreOllisRovnerFrydman}
S. Costa, S. Della Fiore, M. A. Ollis and S. Z. Rovner-Frydman, \emph{On sequences in cyclic groups with distinct partial sums}, Electron. J. Combin. \textbf{29} (2022), no.~3, Paper P3.33.
\bibitem{CostaMoriniPasottiPellegrini}
S. Costa, F. Morini, A. Pasotti and M. A. Pellegrini, \emph{A problem on partial sums in abelian groups}, Discrete Math. \textbf{341} (2018), no.~3, 705--712.
\bibitem{CostaPellegrini}
S. Costa and M. A. Pellegrini, \emph{Some new results about a conjecture by Brian Alspach}, Arch. Math. (Basel) \textbf{115} (2020), no.~5, 479--488.

\bibitem{ErdosGraham}
P. Erd\H{o}s and R. L. Graham, \emph{Old and New Problems and Results in Combinatorial Number Theory}, Monographies de L'Enseignement Math\'ematique, no.~28, Geneva, 1980.

\bibitem{Gordon}
B. Gordon, \emph{Sequences in groups with distinct partial products}, Pacific J. Math. \textbf{11} (1961), no.~4, 1309--1313.

\bibitem{Graham}
R. L. Graham, \emph{On sums of integers taken from a fixed sequence}, in: Proceedings of the Washington State University Conference on Number Theory (Washington State Univ., Pullman, Wash., 1971), Washington State University, Department of Mathematics, Pi Mu Epsilon, Pullman, WA, 1971, pp.~22--40.

\bibitem{GrahamJuggling}
R. Graham, \emph{Juggling mathematics and magic}, ICCM Not. \textbf{1} (2013), no.~1, 7--9.

\bibitem{KSV}
N. Kam\v{c}ev, B. Sudakov and J. Volec, \emph{Bounded colorings of multipartite graphs and hypergraphs}, European J. Combin. \textbf{66} (2017), 235--249.

\bibitem{Kravitz}
N. Kravitz, \emph{Rearranging small sets for distinct partial sums}, Integers \textbf{24} (2024), Paper A113.

\bibitem{KuangWang}
P. Kuang and Y. Wang, \emph{Graham's rearrangement conjecture in finite abelian groups}, arXiv:2610.34424v1, 2026.

\bibitem{LS}
L. Lu and L. A. Sz\'ekely, \emph{Using Lov\'asz Local Lemma in the space of random injections}, Electron. J. Combin. \textbf{14} (2007), no.~1, Paper R63.

\bibitem{MuyesserPokrovskiy}
A. M\"uyesser and A. Pokrovskiy, \emph{A random Hall--Paige conjecture}, Invent. Math. \textbf{240} (2025), 779--867.

\bibitem{PhamSauermann}
H. T. Pham and L. Sauermann, \emph{On Graham's rearrangement conjecture}, arXiv:2602.15797, 2026.

\bibitem{Schrijver}
L. Schrijver, \emph{Rainbow paths in edge-coloured regular graphs}, manuscript, available at \url{https://homepages.cwi.nl/~lex/files/rainbowpath.pdf}.

\bibitem{TT}
R. Tessera and M. C. H. Tointon, \emph{Balls in groups: volume, structure and growth}, arXiv:2403.02485v3, 2026.

\bibitem{Wilson}
C. Wilson, \emph{Rainbow paths in directed graphs}, arXiv:2609.06706v2, 2026.

\end{thebibliography}
\end{document}